\documentclass[11pt]{article}
\usepackage[a4paper,left=22.5mm,right=22.5mm,top=21mm,bottom=22mm]{geometry}
\usepackage{amsmath,amssymb,amsthm,mathtools,microtype,xcolor,booktabs}
\usepackage[T1]{fontenc}
\usepackage{lmodern}
\usepackage{hyperref}
\definecolor{sea}{HTML}{03695E}
\hypersetup{linkcolor=sea,citecolor=sea,urlcolor=sea,colorlinks=true,
pdfauthor={Nikita Lebedev},pdftitle={Maximizing the sum of squared degrees in every fixed rank}}
\newcommand{\E}{\mathbb E}
\newcommand{\Prob}{\mathbb P}
\newcommand{\var}{\operatorname{Var}}
\newcommand{\cc}{\mathcal C}
\newcommand{\obj}{\mathcal S}
\newcommand{\FF}{\mathcal F}
\newcommand{\edgeUnion}{\mathcal U}
\newcommand{\score}{\operatorname{sc}}
\newcommand{\ph}{\varphi}
\newcommand{\floor}[1]{\lfloor #1\rfloor}
\newcommand{\ttt}{\mathcal T}
\newcommand{\mix}{\mathcal M}
\newcommand{\strong}{\mathsf S}
\newcommand{\transfer}{\mathsf T}
\newcommand{\re}{\operatorname{Re}}
\newtheorem{theorem}{Theorem}[section]
\newtheorem{lemma}[theorem]{Lemma}
\newtheorem{proposition}[theorem]{Proposition}
\newtheorem{corollary}[theorem]{Corollary}
\numberwithin{equation}{section}
\newcommand{\R}{\mathbb R}
\newcommand{\one}{\mathbf 1}
\newcommand{\GG}{\mathcal G}
\newcommand{\ind}{\mathbf1}
\newcommand{\ii}{\mathrm i}
\newcommand{\ee}{\mathrm e}
\pdftrailerid{}
\title{Maximizing the sum of squared degrees\\in every fixed rank}
\author{Nikita Lebedev}
\date{December 15, 2026}
\begin{document}
\maketitle
\vspace{-0.7em}
\setlength{\abovedisplayskip}{10pt plus 2pt minus 3pt}
\setlength{\belowdisplayskip}{10pt plus 2pt minus 3pt}
\begin{abstract}
We determine the maximum sum of squared vertex degrees of a simple
$k$-uniform hypergraph with $m$ edges on $n$ vertices. For each fixed
$k$ our formula holds for all sufficiently large $n$, simultaneously
for every $m$. The recursion compares at most $2^{k-1}$ constructions.
At each rank we fill a clique, solve a lower-rank problem for
the link of one additional vertex, and compare the result with
the complementary construction.
For triples, neither the lexicographic nor the colexicographic initial
segment is optimal for asymptotically half of all edge counts.
An inequality for sums of independent random variables shows that
every maximizer is close to a clique or its complement. A simultaneous induction for
two classes of sparse families then gives the exact maximum.
We formalize the extremal formula in Lean, including the arithmetic
certificates.
\end{abstract}

\section{The formula}

Let $\FF$ be a family of $m$ distinct $k$-subsets of
$[n]=\{1,\ldots,n\}$. Write $d_i(\FF)$ for the number of edges
containing $i$ and $\obj(\FF)=\sum_i d_i(\FF)^2$. Put
\[
 P_k(n,m)=\max\{\obj(\FF):\FF\subseteq\binom{[n]}k,\ |\FF|=m\}.
\]
The sum of $|E\cap F|$ over unordered pairs of distinct edges is
$(\obj(\FF)-km)/2$, since vertex $i$ contributes $\binom{d_i(\FF)}2$.
The two objectives therefore have the same maximizers.

Ahlswede and Katona~\cite{ak} solved the graph case.
For upper bounds see de Caen~\cite{decaen} for graphs and
Bey~\cite{bey} for uniform hypergraphs.
Gruslys, Letzter and Morrison~\cite[Sections 1.1 and 5]{glm}
write $P_2(r,m,t)$ for the maximum at rank $r$ on $t$ vertices
and note that determining it was open for $r\ge3$.

Ge and Kong~\cite{gk} study maximizers in restricted size ranges.
Huang, Katona and Yue~\cite[Theorems 5 and 6 of the preprint]{hky}
give exact results under restrictions on the cascade coefficients
and remainder fractions. For fixed $k$, their bound $r$ on the
cascade coefficients satisfies $r=O_k(n^{1/3})$. By their
equation~(1), $\min\{m,\binom nk-m\}\le r\binom{n-1}{k-1}$.
Thus their results on lex and colex concern a vanishing fraction
of the edge counts, consistent with Corollary~\ref{frequency} below.

Define $Q_1(n,m)=m$. For $n\ge k\ge2$ and $0\le m\le\binom nk$,
let $a$ be the largest integer with $k-1\le a\le n$ and $\binom ak\le m$.
Put $t=m-\binom ak$ and $d=\binom{a-1}{k-1}$. Define
\begin{align*}
 W_k(m)&=a d^2+2(k-1)t d+t^2+Q_{k-1}(a,t),\\
 Q_k(n,m)&=\max\left\{W_k(m),\ n D_1^2-2k m'D_1+W_k(m')\right\},\\
 &\hspace{25mm} m'=\binom nk-m,\qquad D_1=\binom{n-1}{k-1}.
\end{align*}
We set $Q_k(n,0)=0$ also when $n<k$.

\begin{theorem}\label{main}
For each fixed $k\ge1$ there is $n_0(k)$ such that
\[
            P_k(n,m)=Q_k(n,m)
    \qquad\left(n\ge n_0(k),\quad 0\le m\le\binom nk\right).
\]
\end{theorem}

For the direct fill $W_k(m)$, take all $k$-sets on $a$ vertices.
If $t>0$, choose a family of $t$ sets of size $k-1$ on these
vertices realizing $Q_{k-1}(a,t)$, and adjoin the same new vertex
to each set. The link degrees sum to $(k-1)t$, giving the cross
term $2(k-1)td$. The reflected fill
is the complement of the direct fill of size $m'$, with $a,t,d$
recomputed for $m'$. Complementation sends each degree $d_i$ to
$D_1-d_i$. Both constructions are attainable at every order.
At rank two they give a quasi-complete graph and a quasi-star.
Theorem~\ref{main} gives the value and a maximizing family
without classifying all ties.

Already for triples the restriction on $n$ is necessary. For $n=2b$ consider all
triples meeting a fixed $b$-set in at least two points. Their
number is $\binom n3/2$. The two degrees are
$\binom{b-1}2+b(b-1)$ and $\binom b2$, each with multiplicity $b$.
In the following three cases this family has a larger score than
the recurrence gives.
\begin{center}\small
\begin{tabular}{rrrr}
\toprule
$n$ & $m$ & $Q_3(n,m)$ & Degree-square sum of this family\\
\midrule
8&28&1,038&1,044\\
14&182&25,818&25,830\\
18&408&101,616&101,664\\
\bottomrule
\end{tabular}
\end{center}
There are exceptions in rank four as well. On eight vertices the
17 four-sets meeting a fixed four-set in at least three points
give four degrees of 13 and four of 4, hence $740>Q_4(8,17)=734$.
Adjoining a ninth vertex to each triple in the first row gives
$1828>Q_4(9,28)=1822$. Adding the distinguished four-set gives
$1952>Q_4(9,29)=1948$. Complements give the corresponding exceptions
at size 53 on eight vertices and sizes 98 and 97 on nine vertices.

For $n=7$, the direct fill of size 24 consists of all triples on
$\{2,\ldots,7\}$ and the four triples $\{1,i,7\}$, $3\le i\le6$.
The link at vertex 1 is a quasi-star. Complementing this family
gives exactly the 11 triples of Gruslys, Letzter and
Morrison~\cite[Section 1.1]{glm}, with squared-degree sum 211.
The lex and colex initial segments of size 11 give 209 and 207,
respectively.

The same extremal problem arises for binary codes of constant
weight, as noted by Kong and Ge in Section~4 of the preprint cited in~\cite{gk}. For earlier
bounds and exact cases see Xia, Fu and Jiang~\cite{xfj}.
Among codes of length $n$, weight $k$ and size $m\ge1$, the minimum
expected Hamming distance between two independent uniform codewords
is, for fixed $k$ and sufficiently large $n$,
\[
                        2k-2Q_k(n,m)/m^2 .
\]
Indeed, exactly $2d_i(m-d_i)$ ordered pairs differ at coordinate $i$.

\subsection{How often the choices matter}\label{words}

Each construction is encoded by a binary word of length $k-1$.
The digits correspond to ranks $k,k-1,\ldots,2$, in that order.
The digit $0$ selects a direct fill and $1$ selects a reflected fill.
Thus the word $11$ gives the score 211 in the seven-point example.
When the link is empty the remaining digits have no effect.

In lexicographic order the earlier
set contains the smallest element of the symmetric difference.
In colexicographic order the later set contains the largest.
The all-zero word gives the colex initial segment. An
initial one followed by zeros gives the lex initial segment,
up to reversal of the vertex labels.

\begin{corollary}\label{frequency}
For each fixed $k\ge2$ and each of the $2^{k-1}$ words, the
number of edge counts $m$ for which that word has a strictly
larger score than all the others is
\[
               2^{1-k}\binom nk+O_k(n^{k-1}).
\]
In particular each word is needed on a positive fraction of
sizes. For large $n$ the fraction of sizes for which neither
the lex nor the colex initial segment is optimal is
$1-2^{2-k}+O_k(1/n)$.
\end{corollary}

\begin{proof}
Normalize a rank-$j$ score at order $N$ by multiplying by
$N/(j^2\binom Nj^2)$ and write $p=m/\binom Nj$.
Uniformly in the choice of subword, the direct and reflected
values are respectively
\[
     p^{2-1/j}+O_j(1/N),\qquad
     (1-p)^{2-1/j}+2p-1+O_j(1/N).
\]
The partial link contributes $O_j(N^{2j-2})$ to the unnormalized
score by its size and the degree bound. For the clique, use
$(a/N)^j=p+O_j(1/N)$ and the leading term of
$a\binom{a-1}{j-1}^2$. The function $p^{2-1/j}$ is Lipschitz on
$[0,1]$. The second estimate follows by complementation.

The difference of the leading terms is strictly concave on
$(1/2,1)$ and antisymmetric about $1/2$. Its zeros at $0,1/2,1$
are simple, as differentiation shows. Except at $O_j(N^{j-1})$
sizes, the direct fill therefore wins for $p>1/2$ and the reflected
fill for $p<1/2$.

Apart from these exceptions the fill has size
$\max\{m,\binom Nj-m\}$. Partition the upper half of the
range into clique blocks
$[\binom aj,\binom{a+1}j)$. A partial block at the start and
the upper endpoint cost $O_j(N^{j-1})$. In each full block the
remainder runs through $0,\ldots,\binom a{j-1}-1$ exactly once,
and the lower score enters with coefficient one. The conclusion
at $j=2$ has already been proved. Induction for a prescribed
remaining word incurs error $O_j(a^{j-2})$ per block, including
the omitted endpoint of the lower problem. Summing gives the
stated error. The last assertion follows from Theorem~\ref{main}
since the total number of tied sizes is $O_k(n^{k-1})$.
This counts winning words, without claiming uniqueness among
all maximizing families.
\end{proof}

\paragraph{Outline of the proof.}
The scalar inequality in the appendix implies that a maximizing
family, after complementation if necessary, is close to a clique.
Section~\ref{dense} shows that the remaining problem involves only
deletions from the clique or only additions meeting its complement
in one vertex. We treat the two cases by a simultaneous induction.
The vertices of large degree determine a family of sets, called
cores, any two of which differ in one point. There are two possible
configurations of the cores. Comparing their contributions reduces
the problem to smaller families.

The scalar inequality uses polynomial majorants in ranks three
to five and nine trigonometric frequencies in higher ranks.
A single interval of reciprocal ranks covers $k\ge32$.
Appendix~\ref{verification} describes the formal proof of
Theorem~\ref{main} and the independent checks of the numerical
inequalities.

\section{Reducing a large family to one clique boundary}\label{dense}

We use the following consequence of the finite calculation in
the appendix, proved as Proposition~\ref{stab} from
Lemma~\ref{scalar} in ranks three to five and
Theorem~\ref{higher} in all higher ranks. An edit is an addition
or a deletion of one edge.

\begin{lemma}\label{profile}
Fix $k\ge3$. For every maximizing family, either the family or
its complement differs by $O_k(\binom nk/n)$ edits from a clique
with at least $(1/2-O_k(1/n))\binom nk$ edges. The estimate is
uniform in the number of edges.
\end{lemma}

\begin{lemma}\label{denselemma}
Fix $k\ge3$. For all sufficiently large $n$, every maximizing
family on $n$ vertices, after complementation if necessary,
has one of the following forms, with $a/n\ge2^{-1/k}-o(1)$.
\begin{enumerate}
\item A clique on $a$ vertices with at most $\binom{a-1}{k-1}$
edges deleted.
\item A clique on $a$ vertices with at most $\binom a{k-1}$ edges
added, each containing exactly one vertex outside that clique.
\end{enumerate}
\end{lemma}

\begin{proof}
Take an arbitrary sequence of maximizers and initially orient
each to have density at least $1/2$. It suffices to find the
claimed forms on a further subsequence of every such sequence.
We use ordinary unnormalized degrees throughout. For any
maximizer, give a $k$-set the score equal to the sum of the
degrees of its vertices. Each member has strictly greater score
than each absent set. Indeed exchanging $E$ for $F$ would change
the objective by $2(\score(F)-\score(E))+|E\triangle F|$.

\paragraph{The initial clique.}
By Lemma~\ref{profile}, after the possible orientation change
we have a clique on $a_0$ points with $a_0/n\ge2^{-1/k}-o(1)$
differing from the family in $O_k(n^{k-1})$ edges.
We first show that the weaker bound $o(n^k)$ already suffices
to control the number of edits after reassigning vertices.

\paragraph{Reassigning vertices.}
Take $A$ to be the vertices of degree at least
$\tfrac12\binom{a_0-1}{k-1}$. Only $o(n)$ vertices change
class since the total absolute degree error is $o(n^k)$.
Put $a=|A|$, $\cc=\binom Ak$, $D=\binom{a-1}{k-1}$.
The oriented family $\FF$ still differs in $o(n^k)$ edges.
Set
\[
 u=|\FF\setminus\cc|/D,\qquad v=|\cc\setminus\FF|/D,\qquad
 L=u+v,\qquad b=D^{-1}\sum_{E\in\FF}|E\setminus A|,\qquad
 z_i=\frac{d_i(\FF)-d_i(\cc)}D .
\]
We have $L=o(n)$, $b\ge u$ and $\sum_i|z_i|\le kL$.
Also
\[
    |z_i|\le\gamma+o(1),\qquad
    \gamma=\max\{1/2,\,2^{1-1/k}-1\}<1
\]
uniformly, by the reassignment threshold and the maximum possible
degree $\binom{n-1}{k-1}$. With $y=u-v$, expanding the square gives
\begin{equation}\label{dense-exp}
       \frac{\obj(\FF)-\obj(\cc)}{D^2}-(2k-1)y
                       =-L-2(b-u)+\sum_i z_i^2 .
\end{equation}

\paragraph{Bounding the number of edits.}
For comparison write $|\FF|=\binom{a+j}k+t$ with
$0\le t<\binom{a+j}{k-1}$. We have $j=o(n)$ by the limiting
densities and $|j|=O_k(L+1)$ by counting clique steps.
Each step on this range has size increment
$D[1+O_k((|j|+1)/n)]$, and objective increment
$D^2[2k-1+O_k((|j|+1)/n)]$
by differencing $a\binom{a-1}{k-1}^2$.
Filling the final partial link arbitrarily, both increments on
that step are bounded in the respective units. Therefore the
left side of \eqref{dense-exp} is at least $-O_k(1+L^2/n)$.

If $L\to\infty$ along a subsequence, fix
$0<\eta<(1-\gamma)/(2k)$. There are $O_{k,\eta}(L)$ vertices
with $|z_i|\ge\eta$. Only $O_{k,\eta}(L^2 n^{k-2})=o(LD)$ sets
can meet two or more of them. Counting edits shows that the sum
of absolute errors on these vertices in units of $D$ is at most
$L+o(L)$. Thus $\sum_i z_i^2\le(\gamma+k\eta+o(1))L$,
contradicting the preceding lower bound. Hence $L=O_k(1)$.

\paragraph{Only one intermediate degree.}
When $L$ is bounded, the final partial link with $t$ edges
adds $2(k-1)t\binom{a+j-1}{k-1}+t^2+O_k(n^{2k-3})$ to the
clique objective, since every degree in its link is $O_k(n^{k-2})$.
Writing $\ph(y)=\{y\}(1-\{y\})$ with $\{y\}=y-\floor y$,
we conclude that the left side of \eqref{dense-exp} is at least
$-\ph(y)+o(1)$. Here $y=j+t/D+o(1)$ and $\ph$ is continuous
and periodic, including at integers.

For $x\ge0$ set $H(x)=x-\ph(x)=\floor x+\{x\}^2$.
This is the largest squared sum of a list of nonnegative numbers
at most one with sum at most $x$, by concentrating mass at the cap.
It is strictly increasing and superadditive. Consequently $\ph$
is subadditive on the nonnegative line, hence on the whole line
by periodicity. It is even.

Pass to limits $u\to U$, $v\to V$ and coordinatewise limits of
the positive and negative magnitudes of $z_i$ separately, ordered
decreasingly and padded by zeros. Their squared sums converge
since a bounded absolute sum bounds the squared tail beyond $b'$
entries by $O_k(1/b')$ on the chosen subsequence. The limiting
lists have total masses at most $U,V$, respectively, since only
$O_{k,b'}(n^{k-2})=o(D)$ edits can meet two or more of a fixed
number $b'$ of vertices. It follows from \eqref{dense-exp} that
\[
 \ph(U-V)\ \ge\ U+V-\lim\sum_i z_i^2
     \ \ge\ U+V-H(U)-H(V)
     \ =\ \ph(U)+\ph(V)\ \ge\ \ph(U-V).
\]
Thus both lists attain their largest possible squared sums.
Since no entry can exceed $\gamma<1$, both $U,V$ are less
than one. Indeed for mass at least one attaining the maximum would
require an entry equal to one. Now
$\ph(U)+\ph(V)-\ph(U-V)=2\min(U,V)(1-\max(U,V))$,
so at most one of $U,V$ is positive. Its mass is concentrated at
one vertex and is at most $\gamma$.

Therefore all $z_i$ are uniformly $o(1)$ apart from at most one
exception of magnitude at most $\gamma+o(1)$. The normalized
score of an edge has main term $|E\cap A|$, and that one exception
affects a comparison by at most $\gamma+o(1)$.
Thus edges with more vertices in $A$ have strictly larger scores.
The score rule shows that $\FF$ contains or is contained in $\cc$.
As the number of edits is at most $(\gamma+o(1))D$, additions
can only meet the outside once. One outside point already permits
$\binom a{k-1}$ such additions. This proves the lemma.
\end{proof}

\section{Two statements about sparse families}

Throughout, ranks are fixed and orders tend to infinity.
The ordinary host has $n$ points. A mixed host has $n-1$
ordinary points and $j$ special points, and permits only $k$-sets
with exactly one special point. Put
\[
               D_s=\binom{n-s}{k-s}\quad(0\le s\le k),
                  \qquad D_s=0\quad(s>k).
\]
Both assertions below are to hold eventually along every sequence
of admissible parameters. For $k=2$ interpret $1/(k-2)$ as infinity.

\begin{description}
\item[$\strong_k$] For $0\le t\le D_1$, the ordinary maximum
is $t^2+P_{k-1}(n-1,t)$. The mixed maximum has the same value
if $j\ge1$ and $\limsup j/n<1/(k-2)$.
\item[$\transfer_k$] For any $t\le\binom nk$ the mixed objective
is at most $P_k(n,t)$ if $\limsup j/n<1/(k-1)$.
\end{description}
The lower constructions for $\strong_k$ have one common vertex,
chosen special in the mixed case. Any ordinary family having a common vertex has objective at most this value. In the mixed case a common
special vertex gives the same conclusion. With a common ordinary
vertex the conclusion follows by $\transfer_{k-1}$ for its link,
since the new ordinary part has $n-2$ vertices. Take $\transfer_1$
to mean the trivial comparison of singleton families whenever
the comparison is feasible.

For $k=2$ a star attains the pairwise intersection bound in
$\strong_2$. In the graph transfer, $\limsup j/n<1$ gives $j\le n-1$
for all large $n$. The empty family is immediate. For $t>0$ the
bipartite theorem of Ahlswede and Katona~\cite{ak}, in the form
of~\cite[Lemma 1]{zz}, gives $\transfer_2$. A bipartite maximum fills
a rectangle of width $n-1$ one row at a time. Cell $(i,j')$
contributes $2(i+j')-2$ to the objective when added in row order.
Filling the upper triangle $i\le j'\le n-1$ in the same order
instead corresponds to the lexicographic graph with pair
$\{i,j'+1\}$, with the same contribution per cell. If the last
used rectangle row is $b$, the omitted cells have $i+j'\le2b-1$
and their replacements have $i+j'\ge2b$. This proves the comparison.

The only further ingredient is a comparison at larger edge counts
in Lemma~\ref{linklemma} below. We prove it independently of the
two sparse statements.

\begin{proof}[Proof of Theorem~\ref{main} assuming $\strong_k$]
We induct on $k$, starting with singletons and the graph
theorem of Ahlswede and Katona~\cite{ak}. For $k\ge3$ apply
Lemma~\ref{denselemma}. When the number of deleted edges is
fixed, the cross term with the clique depends only on that number.
The same holds for additions meeting the outside in one vertex.
It therefore suffices to maximize the squared-degree sum of the
deleted or added family.

For deletions, apply ordinary $\strong_k$ on $a$ points and
take the complement of the missing link. This leaves a clique
on $a-1$ points with an optimal partial link. If edges are added,
apply mixed $\strong_k$ at order $a+1$, with
$a$ ordinary points and $n-a$ special points. This is admissible
since $(n-a)/a\le 2^{1/k}-1+o(1)<1/(k-2)$. The result is a
clique on $a$ points with an optimal partial link. A full link
completes the next clique, and no link is needed for a clique itself.

Since $a/n\ge2^{-1/k}-o(1)$, the link orders tend to infinity
with $n$, even when the original family is small. The induction
hypothesis applies to each link. Undoing the possible
complementation gives the stated formula.
\end{proof}

We prove $\strong_k$ and then $\transfer_k$ by induction on
$k\ge3$, using both statements in all smaller ranks.

\paragraph{Elementary tools.}
Give an available set the score equal to the sum of current
degrees at its vertices. In a maximizing family every member has
strictly greater score than every available nonmember. Exchanging
$E$ for $F$ would change the objective by
$2(\score(F)-\score(E))+|E\triangle F|$.
For two disjoint families (no common edge) the cross term in their
union is twice the total score of the second in the first.

We also use a comparison on changing the ground set by a fixed
number of vertices. If $y$ edges of rank $h$ fit on both ground sets
of orders $N$ and $N-O(1)$, then
\begin{equation}\label{shrink}
   0\le P_h(N,y)-P_h(N-O(1),y)\le O(y^2/N).
\end{equation}
Indeed delete the required number of uniformly random vertices.
Each ordered pair in $\obj=\sum_{E,F}|E\cap F|$ is lost with
probability $O(1/N)$. Restore the cardinality arbitrarily.
This gives the sharper bound $O(P_h(N,y)/N)$, which we also
use with $P_h(N,y)\le hy\binom{N-1}{h-1}$.
At fixed order $P_h$ is nondecreasing in the number of edges,
since adding edges can only increase degrees. Changing the edge
count by $w$ while both counts are at most $y$ costs at most
$2hy|w|$ in this objective, by deleting edges.

\section{The leading patterns at a fixed scale}\label{patterns}

To prove $\strong_k$ we proceed from smaller cardinalities to larger
ones. For $s=k,k-1,\ldots,1$ prove both host conclusions for
every sequence with $t=o(D_{s-1})$, always with $t\le D_1$.
At $s=k$ use a fixed $(k-1)$-set through every edge, feasible
since $t=o(n)$. This is optimal by pairwise intersections.
In the mixed host use a fixed special point as part of this set.

At a subsequent step suppose a sequence of failures exists.
Take maximizers and pass to subsequences so that
$t/D_s\to c\in[0,\infty]$. Zero is covered by the preceding step.
For the mixed host we can enlarge $j$ to $\lfloor\beta n\rfloor$
for a fixed
\[
      \max\{\limsup j/n,1/(k-1)\}<\beta<1/(k-2).
\]
This preserves failure. For finite $c$ choose also
$\beta(k-s)\ne\{c\}$. Take maximizers in this enlarged host.

\paragraph{Limits of degrees.}
Order vertices by decreasing degree. On an edge chosen uniformly
from the maximizing family record the subset of its vertex indices.
By taking a diagonal subsequence, its intersection with each fixed
initial interval converges in distribution. The consistent limiting
laws define a random subset $R$ of the positive integers of size
at most $k$. In the mixed case stabilize also the classes of all
fixed indices. Write $w_i=\Prob(i\in R)$.
For an independent copy $R'$ we have
\[
              \lim\frac{\obj}{t^2}=\sum_i w_i^2=\E|R\cap R'|.
\]
Indeed the normalized degrees sum to $k$ and are decreasing, so the
squared sum after index $b$ is at most $k^2/b$.

If $c=\infty$ then $s\ge2$ and $|R|\le s-1$ almost surely,
because any given $s$-set supports $O(D_s)=o(t)$ edges.
Choosing a fixed $(s-1)$-set through all edges gives limiting
objective at least $s-1$ in these units. Thus $R$ is a
deterministic $(s-1)$-set. Each of its vertices has degree
$(1-o(1))t$ and all others have degree uniformly $o(t)$.
This set fits the host since it occurs with positive probability.
It supports $\Omega(D_{s-1})$ available edges by the choice of
$\beta$, so the score rule forces every edge to contain it.
This gives a common vertex.

At $s=1$, $t\le D_1$ gives $c\le1$. Since $|R|\le1$ almost
surely, comparison with a star forces a deterministic singleton.
Every point in the enlarged host has capacity at least $D_1$,
including the ordinary vertices of the mixed host by
$\beta(k-1)>1$. The score rule again finishes.
We may therefore assume
\[
             2\le s\le k-1,\qquad 0<c<\infty,\qquad
             c=\ell+\delta,\quad \ell=\floor c,\quad 0\le\delta<1.
\]
Use
\[
             h=k-s,\qquad D=D_s,\quad e=D_{s+1},\quad g=D_{s+2}.
\]
In particular $e/D=h/(n-s)$ and $g/e=(h-1)/(n-s-1)$,
including $g=0$ when $h=1$.

\paragraph{Cores.}
Now $|R|\le s$ almost surely. For each $s$-set $P$ put
$m_P=c\Prob(R=P)$. This is the limiting number of edges containing
$P$, divided by $D$. We have $m_P\le1$ and $\sum_P m_P\le c$.
In fact a mixed $P$ with no special vertex has capacity
$(\beta h+o(1))D$ with $\beta h<1$, and a mixed $P$ with one
special vertex has capacity exactly $D$. Thus every full core
in the mixed host must contain one special point.

Consequently
\begin{equation}\label{pat}
        \lim\frac{\obj}{D^2}
        =c^2\E |R\cap R'|
        \le (s-1)c^2+\sum_P m_P^2
        \le (s-1)c^2+\ell+\delta^2 .
\end{equation}
Two patterns meet in at most $s-1$ points except for two identical
$s$-sets. The last inequality concentrates mass into entries of
size at most one. This can first be applied to finite truncations.
Equality requires total mass $c$ and at most one strictly fractional
entry, since otherwise transferring mass increases the sum.

Both inequalities are equalities. Fix an $(s-1)$-set $B$, including
one special point if needed, and fill its extensions by successive
new vertices one vertex at a time. The first boundedly many classes
each have $D+O(e)$ available edges. Therefore $\ell$ further vertices
have limiting degree one in units of $D$ and, if $\delta>0$,
another has limiting degree $\delta$. The vertices of $B$ have
limiting degree $c$. This attains the upper bound, even for an
integer approached from below.

Call the $\ell$ sets with $m_P=1$ full cores, and the possible
remaining set of positive mass the partial core. Now $R$ is always
a core and distinct cores meet in exactly $s-1$ points.
Thus they either contain a common $(s-1)$-set, or lie in an
$(s+1)$-set. Indeed after fixing two distinct cores $B+i,B+j$,
any core omitting an element of $B$ must contain $i,j$ and all
but one of $B$. Its presence rules out $B+v$ for $v\notin B+i+j$.
We call the two patterns a star and a top, using the star
description for one or two cores whenever possible.

\paragraph{From patterns to full families.}
Uniformly over available edges $E$, the score divided by $D$ is
\[
                             \sum_P m_P |E\cap P|+o(1).
\]
This follows from the degree limits and the decreasing order.
Edges containing a core $P$ have leading score at least
$(s-1)c+m_P$, while all other edges have leading score at most
$(s-1)c$.

If $\delta>0$, the partial core has unused capacity by the choice
of $\beta$. It also has present extensions meeting the bounded
union of core vertices only in that core. Hence every edge contains
some core, and all available extensions of full cores are present.
If these cores, including the partial one, have a common vertex,
we are done. Otherwise they form a top with $\ell=s$ full cores
and one partial core. The full cores meet in one point $v$.
In the mixed host, $v$ is special and the other top points are
ordinary. Each full core contains exactly one special point, and the
alternative with all $\ell$ omitted labels special would put
$\ell-1$ special points in every full core for $\ell\ge3$, or
both in the partial core for $\ell=2$. The added edges of the partial core
avoid $v$, since extensions containing it are already present.

If $\delta=0$, let $\edgeUnion$ denote the union of all available
extensions of the full cores. By the score rule the maximizing
family either contains or is contained in $\edgeUnion$, differing
in $o(D)$ edges.
For later use the smaller-cardinality step of $\strong_k$ implies
that any $y=o(D)$ edges in either host have objective at most
\begin{equation}\label{resid}
                     s y^2+P_h(n-s,y).
\end{equation}
First apply that step at rank $k$, then ordinary $\strong_{k-1}$
and so on down through rank $h+1$. All these cardinalities fit,
since the last complete star has size $D$.
This also applies to a subfamily of available additions or deletions
without any claim about the location of its maximizing example.

\section{Comparing full cores}\label{bases}

We use the centered objective $\obj-(s-1)t^2$, where $t$ denotes
the current size. For any base family of size $U$ the centered
score of an edge is its base score minus $(s-1)U$. Adding $y$
edges increases the centered objective by twice their total
centered score plus their own centered objective. For deletions
the sign of the score term is reversed. This is the square expansion.

\paragraph{Ordinary star base.}
It suffices to compare to constructions in the ordinary host with
a common vertex. A mixed host realizes them by designating that
vertex as special and using the $n-1$ ordinary points for the rest.
Take the family of all edges containing a fixed set $B$ of
$s-1$ points and at least one of $\ell\ge1$ prescribed leaves.
Its size, the degree on any point outside the center and leaves,
and its centered objective are respectively
\begin{align}
 U_f&=\ell D-\binom\ell2 e+O(e/n),\nonumber\\
 f&=\ell e-\binom\ell2 g+O(e/n^2),\nonumber\\
 S_f&=\ell D^2+(n-s+1-\ell) f^2 .\label{star}
\end{align}
The first two formulas are inclusion--exclusion. Each leaf has
degree $D$ and each center point degree $U_f$.
For $w\ge0$ with $0\le w/D\le1-\eta$ for fixed $\eta>0$,
we can add $w$ edges through $B$ and a fresh leaf while avoiding
the old leaves. Use an optimal rank-$h$ link on the other
$n-s-\ell$ points. The resulting centered objective is
\begin{equation}\label{add}
             S_f+2(h+1)f w+w^2+P_h(n-s-\ell,w).
\end{equation}
We can also delete $w=o(D)$ edges through just one leaf,
avoiding all other leaves. The value is
\begin{equation}\label{del}
              S_f-2(D+h f)w+w^2+P_h(n-s-\ell+1,w).
\end{equation}

\paragraph{Top base.}
For $\ell\ge3$ full cores in an $(s+1)$-set, each omits one of
$\ell$ distinguished points. Call these the leaves, and the
$s+1-\ell$ others the central points. In the mixed case the unique
special point belongs to the center since each of the full cores
contains exactly one, ruling out all leaves being special since
$\ell\ge3$. We may thus count inside an ordinary host of size $n$,
with other specials isolated.
The same calculation applies when $\ell=2$ and there is a partial
core, provided that in the mixed case the common point is special.
Since every overlap of at least two cores gives the same family
of size $e$, the size is $U=\ell D-(\ell-1)e$.
Each central point has degree $U$, each leaf degree $U-D+e$,
and the outside ordinary points have degree $f_t=\ell e-(\ell-1)g$.
The centered objective of this base is
\begin{equation}\label{top}
             S=\ell D^2-(\ell-2)e^2+(n-s-1)f_t^2 .
\end{equation}
This follows on expanding
$(2-\ell)U^2+\ell(U-D+e)^2$.

Suppose first $\ell\ge3$. A member of the base has centered
score at least $D-O(e)$ by the degree formulas. An available
nonmember has centered score at most $e+h f_t$ for all large $n$.
In fact if it meets any full core in fewer than $s-1$ points it
loses at least $D-O(e)$ against the centering term. Otherwise
it must miss precisely one central point and contain all leaves.
To see this, if $b$ central points are missing and the leaf
omission indicators are $z_i$, then
$b+\sum z_i-z_j=1$ for each $j$. All $z_j$ agree, and all ones
is impossible. The contribution from central points and leaves
after centering is therefore
$\ell(U-D+e)-(\ell-1)U=e$.
The same upper score holds on the partial-core additions when
$\ell=2$ because those additions miss the center and contain
both leaves.

\paragraph{The gain at the junction.}
Write $\Delta=U-U_f$ and $A=\binom{\ell-1}2$.
For $\ell\ge3$ we have $\Delta=A e+O(e/n)$ and
\begin{align}
 \frac{S_f+2(h+1)f\Delta+\Delta^2-S}{e^2}
     &=-(\ell-2)(\ell^2-1)-2\ell A(h-1)+2(h+1)\ell A+A^2+o(1)
         \nonumber\\
     &=(\ell-2)(\ell-1)^2+A^2+o(1)>0 . \label{junction}
\end{align}
Indeed use \eqref{star}, \eqref{top} and $ng/e\to h-1$.
For $\ell=2$ the two bases coincide, $\Delta=0$ and the gain is zero.

\paragraph{Additions.}
Consider a top with $y$ additions. For $y=o(D)$ their own centered
objective is at most $y^2+P_h(n-s,y)$ by \eqref{resid}.
For a partial core, $y/D\to\delta\in(0,1)$ and the same bound
holds. Indeed every added edge contains that fixed $s$-set.
The remaining $h$-sets are ordinary on at most $n-s$ points or,
in the mixed case, contain one of the remaining special points
and $h-1$ ordinary points outside the partial core.
Apply $\transfer_h$ with $n-s$ as the comparison order.
For $h\ge2$ we have $\beta<1/(k-2)\le1/(h-1)$,
and for $h=1$ only the number of singletons matters, and $y\le n-s$ eventually.

Compare with \eqref{add} at $w=y+\Delta$.
Beyond \eqref{junction} the gain is at least
\[
       2y\big((h+1)f-e-h f_t+\Delta\big)
                   +P_h(n-s-\ell,y+\Delta)-P_h(n-s,y).
\]
The coefficient in parentheses is
$(\ell-1+A+o(1))e$. The loss on the two $P_h$ terms is $o(e y)$
for $y>0$. For $y=o(D)$ use \eqref{shrink} and $y^2/n=o(e y)$.
For a partial core use the stronger $O(P_h/n)=O(e y/n)$ form.
Increasing the link size cannot reduce the optimum, and the
new link has room since $y/D$ stays below one.
Thus every such top is beaten, except that at $\ell=2,y=0$ the
base already is a star.

\paragraph{Deletions.}
Let $\ell\ge3$ and remove $z=o(D)$ edges from the top base.
By \eqref{resid} the value is at most
\[
                   S-2Dz+O(ez)+z^2+P_h(n-s,z).
\]
If $z\le\Delta$, take $w=\Delta-z$ in \eqref{add}.
Even dropping its $P_h$ term, the junction advantage decreases by
only $O(ez)$ while the top loses $2Dz-O(ez)$. Indeed $z\le\Delta=O(e)$
and $P_h(n-s,z)\le hez$ by the maximum degree $e$ of the link.
If $z>\Delta$ use
\eqref{del} with $w=z-\Delta$. Since $S_f-S=O(e^2)$,
the advantage is at least
\[
                     2D\Delta-O(e^2+ez+z^2/n)>0 .
\]
Here \eqref{shrink} and deletion of $\Delta$ edges cost
$O(z^2/n+z\Delta)$ on the links.
This disposes of the top cases.

\section{Additions to a star base}\label{extras}

It remains to treat the integer case where the full cores form
a star with center $B$, $|B|=s-1\ge1$. If the maximizing family
is contained in the full base it already has a common vertex.
Write $y=o(D)$ for the positive number of additions otherwise.

In every case we may add $y$ edges containing $B$ and avoiding
all leaves. Such edges have leading base score $(s-1)\ell D$.
In the mixed case with no special point in $B$ we may use the
same special vertex outside the leaves in all $y$ additions.
There are $(1+o(1))D$ ways to complete this prescribed core. The score rule, since $y=o(D)$,
rules out additions meeting a core in at most $s-2$ points.
Every added edge therefore either contains $B$ and avoids all
leaves, or misses a single vertex of $B$ and contains every leaf.
Call these two types regular and exceptional. If $\ell\ge2$ and a
mixed $B$ has no special vertex, all leaves are special and the
exceptional type is impossible. We may otherwise use
\eqref{star} for the base, choosing the common special vertex
as part of $B$ when $\ell=1$ in the mixed case.

\subsection{Two or more leaves}

Let $\ell\ge2$ and suppose $b>0$ of the additions are exceptional.
In the mixed case the center $B$ must then contain the special
point of the base. Write $x=n-s$. The centered base score of a
regular addition is $(h+1)f$. An exceptional edge uses $s-2$
vertices of $B$ and all $\ell$ leaves. This leaves $h+2-\ell$
places, each of base degree at most $f$ since a new special point
has base degree zero. Thus the loss in centered score is at least
\begin{align*}
 L_*&=(\ell-1)f-\ell D+U_f\\
    &=\sum_{i=2}^{\ell}(i-1)\binom{x-i}{h-1}
     \ \ge\ \binom{\ell}{2}\binom{x-\ell}{h-1}.
\end{align*}
Indeed $f=\binom{x}{h}-\binom{x-\ell}{h}$ and
$U_f=\sum_{i=0}^{\ell-1}\binom{x-i}{h}$, so the sum follows by
telescoping. In particular $L_*\ge (1-o(1))e$, including when
$h=1$.

Compare with $y$ regular additions through a fresh leaf as in
\eqref{add}. For the additions alone, \eqref{resid} bounds the
advantage of the original over the replacement by
$P_h(n-s,y)-P_h(n-s-\ell,y)=O_{k,\ell}(y^2/n)$ by \eqref{shrink}.
The base score term gains at least $2bL_*$. Thus maximality implies
\begin{equation}\label{few}
                    be=O(y^2/n),\qquad b=o(y),
\end{equation}
using $ne\asymp_k D$ and $y=o(D)$. In particular $y\to\infty$
along any subsequence with $b>0$.

Remove $B$ from the $v=y-b$ regular additions. They give a family
$\ttt$ of $(h+1)$-sets on $N=x+1-\ell$ ordinary points.
Since $h+1<k$ and $v=o(D)$, the ordinary
statement $\strong_{h+1}$ gives
\[
        \obj(\text{regular additions})\le s v^2+P_h(N-1,v).
\]
The replacement has objective $s y^2+P_h(N-1,y)$ for the
additions alone. Its gain over the regular additions alone
is therefore at least $2svb+s b^2$.

For an exceptional edge let $T$ be its intersection with the
$N$ outside points. Its intersection sum against the regular
additions is $(s-2)v+\sum_{i\in T}d_i(\ttt)$.
For $a=1,2$ use $z\le a+\binom z{a+1}$ at $z=|F\cap T|$ for
every $F\in\ttt$. Counting extensions of pairs and triples gives
\[
 \sum_{i\in T}d_i(\ttt)\le \min\{v+B_2,2v+B_3\},\quad
 B_2=\binom k2\binom{N-2}{h-1},\quad
 B_3=\binom k3\binom{N-3}{h-2},
\]
with $B_3=0$ for $h=1$. Indeed $|T|\le h+2-\ell\le k$, and a given
$(a+1)$-set has at most $\binom{N-a-1}{h-a}$ extensions for
$h\ge a$. For $h=1$ no triple occurs.

Set $C_2=\binom k2$ and $G=L_*+2v-\min\{v+B_2,2v+B_3\}$.
The exceptional additions themselves have objective at most $kb^2$.
Including both cross terms, the gain from replacing all $y$
additions is at least
\begin{equation}\label{star-replacement}
                        2bG-(k-s)b^2 .
\end{equation}
Since $N=x+1-\ell$, the lower bound on $L_*$ gives $B_2\le C_2 L_*$
and $2B_3\le L_*$ for large $n$. The latter holds as soon as
$2\binom k3(h-1)\le x-\ell$, by
$\binom{N-3}{h-2}\le\frac{h-1}{x-\ell}\binom{x-\ell}{h-1}$
for $h\ge2$. Thus $G\ge L_*/2>0$ and $v\le G+B_2\le(1+2C_2)G$.
Since $b=o(v)$, eventually $(1+2C_2)(k-s)b\le v$, so the gain
is at least $bG>0$. This contradicts maximality.
Thus eventually every addition contains $B$.

\subsection{A single full core}

Write $C$ for the unique full core of size $s$. Each added edge
misses exactly one vertex of $C$. If mixed, let $b$ be the number
of these additions missing the special vertex of $C$, and otherwise
put $b=0$. All other added edges contain $h+1$ ordinary points
outside $C$ and have equal centered score $(h+1)e$. The $b$
exceptional ones include another special and have score lower by
$e$. Comparison with \eqref{add} again gives \eqref{few}.

\paragraph{Encoding the omitted label.}
Suppose first $b\le2e$. Form a new mixed family $\mix$ of rank
$h+2$ with $n-s$ ordinary points, those outside $C$ in the ordinary
part. For each nonexceptional edge take its $h+1$ ordinary points
outside $C$ and a special label denoting its missing vertex.
For each exceptional edge take its $h$ ordinary points outside $C$,
add a further ordinary point, and use its actual new special point
as its special label, distinct from all omission labels. For each
fixed special label choose the extensions of $h$-sets to
$(h+1)$-sets injectively. Hall's condition holds by double counting
since each $h$-set has $n-s-h$ extensions and each extension
contains $h+1$ such subsets.

If the omission counts are $y_i$ on $C$, their sum is $y$ and
the contribution of $C$ to the degree squares of the additions is
$(s-2)y^2+\sum_{i\in C}y_i^2$.
The new special labels capture all these squares except $b^2$,
and capture also the squared degrees of any new special vertices.
Ordinary tail degrees only increase. Hence
\begin{equation}\label{encoding}
                 \obj(\text{additions})
                  \le (s-2)y^2+\obj(\mix)+b^2.
\end{equation}
Apply $\strong_{h+2}$ to $\mix$ with comparison order $n-s+1$.
The ratio of special points to this order is at most
$\beta+o(1)<1/h$ in the mixed case, or $o(1)$ otherwise.
If $s=2$ then $h+2=k$, and the preceding smaller-cardinality
step applies since $y=o(D_2)$ also at the new order. Otherwise
this is a smaller rank. Thus
\[
               \obj(\mix)\le y^2+P_{h+1}(n-s,y).
\]
This last value is achievable by using one omission label and
an optimal link on the ordinary tail. In the original family
we then have a common vertex, with a common special vertex in
the mixed case. The extra $b^2$ in \eqref{encoding} is canceled
by the base penalty $2be$. This proves the upper bound.

\paragraph{Many omissions of the special vertex.}
Finally suppose $b>2e$. By \eqref{few}, $b=o(y)$, so
$y/e\to\infty$. The regular $y-b$ additions again admit the
omission encoding. Now $\obj(\mix)$ for these additions alone
is the sum of squared omission counts and the squared degrees
in their ordinary tail. By maximality, all $y$ original additions
have objective at least $s y^2$ on their own. Indeed the competitor
\eqref{add} attains at least this much and has no smaller total
base score. Deleting the $b$ exceptional edges costs $O_k(by)$.
Subtracting $(s-2)(y-b)^2$ for the core as in the encoding gives
$\obj(\mix)\ge2y^2-o(y^2)$.
There are at most $s$ omission labels and each pair of ordinary
tail vertices has codegree $O_k(e)=o(y)$, by counting their
extensions for each label. The sum of omission squares is at most $y^2$. To control the tail let
$\tau=(e/y)^{1/3}$ and take vertices of tail degree at least
$\tau y$. There are $O_k(1/\tau)$ of them, with total degree
at most $y+O_k(e/\tau^2)=y+o(y)$ by the pair bound. The other
vertices contribute $O_k(\tau y^2)$ to the squared sum.
Thus the sum of tail squares is at most $y^2+o(y^2)$.
Near equality forces both a single omission label and a single
tail vertex to occur $(1-o(1))y$ times, by bounding each squared
sum by the maximum times the corresponding total degree on the
large entries.

The omitted label is an ordinary vertex
of $C$. A fresh regular edge omitting that vertex and using the
large tail vertex is available since their joint capacity is
$(1+o(1))D$. Among scores from the additions it gains $y-o(y)$
on $C$ over an exceptional member, by retaining the special
vertex. On the tail it has score $y-o(y)$ and can lose only
$o(y)$, since all remaining tail degrees including new special
degrees are $o(y)$. The base also favors this replacement.
This contradiction finishes the single-core case and proves
$\strong_k$ at every scale.

\section{A comparison for links with a prescribed class}\label{mix}

\begin{lemma}\label{linklemma}
Let $a$ denote the comparison order and fix $k\ge2$.
On $a-1$ ordinary points and $j$ additional points, take
$t\le\binom ak$ edges, each containing $k-1$ ordinary points
and one additional point. If $t/a^{k-1}\to\infty$ and
$\limsup j/a<1/(k-1)$, then eventually the sum of the
squared degrees is at most $P_k(a,t)$.
\end{lemma}
\begin{proof}
Put $l=k-1$, $D=\binom{a-1}l$ and $z=t/D\to\infty$.
Use units of $D$ for degrees, and of $D^2$ for the objective.
Let $x_i$ be the degree of the $i$th additional point. Thus
$0\le x_i\le1$ and $\sum x_i=z$.
Write $v_i$ for the vector of contributions of this row to the
ordinary degrees, centered by subtracting $l x_i/(a-1)$ at every
ordinary point. A row is a family of $l$-subsets. By the first
projection inequality \eqref{rowineq} below,
\[
                 \|v_i\|_2^2\le\frac l{a-1}x_i(1-x_i).
\]
More generally, for an indicator $X$ on the uniform $l$-sets
with mean $p_X$ we have
\begin{equation}\label{rowineq}
  \frac l{a-1}\sum_b \big(\E[X\mid b\text{ present}]-p_X\big)^2
                                                  \le p_X(1-p_X).
\end{equation}
To see this, sample $l$ independent uniform points and complete
the distinct labels uniformly to an $l$-set. The completed set is
uniform and, given the first label, uniform among sets containing
that label by symmetry. The sum of the variances of the centered
conditional expectations of $X$ on the individual iid labels is
at most $\var X$, by orthogonality. This proves \eqref{rowineq}.
The entries of $v_i$ are $l/(a-1)$ times these differences.

Let $B=l^2 z^2/(a-1)$ and $A_0=\sum x_i(1-x_i)$.
The mixed objective in our units satisfies
\begin{equation}\label{mixbound}
    S=\sum x_i^2+B+\left\|\sum v_i\right\|_2^2
                      \le B+z-(1-jl/(a-1))A_0
\end{equation}
by Cauchy--Schwarz. Here $1-jl/(a-1)$ is bounded away from zero. In this section constants in the estimates can depend on $k$ and on this lower bound.

\paragraph{Positive limiting density.}
Pass to a subsequence such that $t/\binom ak=kz/a\to\rho$.
If $\rho>0$, convert \eqref{mixbound} to the scale of the ordinary
centered objective by subtracting $k^2z^2/a$ and multiplying by
$k/a$. The resulting upper limit is at most
$\rho-(2-1/k)\rho^2$. On the $a$ comparison points take the complement
of a clique occupying fraction $(1-\rho)^{1/k}+o(1)$ of the points.
This complement, rounded to the specified cardinality, has limiting centered
objective
\[
       k\big((1-\rho)^{2-1/k}-(1-\rho)^2\big)
                    \ \ge\ \rho-(3/2-1/(2k))\rho^2 .
\]
Rounding costs $O_k(1/a)$ in this scale by editing $O_k(a^{k-1})$
edges. The inequality follows from the second-order Taylor polynomial
at zero and nonnegative third derivative on $[0,1)$, followed by
continuity. There is a strict gap since $k\ge2$.

\paragraph{A bound for the small rows when $z=o(a)$.}
Write $h(x)=\floor x+\{x\}^2$, which is the function denoted by $H$ in Section~\ref{dense}. We first give an elementary estimate for any $k$-graph of
$sD$ edges with $s=O_k(1)$, maximum degree at most $D$ and
pair degrees $O_k(D/a)$. Its squared degree sum in the chosen
units is at most
\begin{equation}\label{small}
                         h(s)+O_k(s/a).
\end{equation}
If $s\le1$, sum the intersection sizes over ordered pairs of edges,
including identical pairs. Any intersection of size $b$ satisfies
$b\le1+\binom b2$, so the total in units of $D^2$ is at most
$s^2+O_k(s/a)$ by the pair-degree bound.

For $s>1$ with a fixed upper bound, repeatedly remove all edges
through one vertex of current normalized degree $w>1/(2k)$,
stopping if the remaining mass is at most one.
There are $O_k(1)$ removals. At each removal the contribution lost
is $w^2+O_k(1/a)$, since every other degree changes by $O_k(1/a)$
and the sum of degrees is bounded.
If the remaining mass $s'$ is above one with all degrees at most
$1/(2k)$, the remaining squared sum is at most $s'/2\le h(s')$.
Otherwise use the preceding small-mass bound. Since $w^2=h(w)$,
superadditivity gives \eqref{small}.

Suppose $A_0=O_k(1)$, as will be forced below in any counterexample.
Call a row large when $x_i>1/2$. The mass of the small rows and
the total deficits $\sum_{\rm large}(1-x_i)$ are each at most
$2 A_0$. The small rows form a mixed family to which
\eqref{small} applies. Each ordinary degree is at most $jlD/(a-1)<D$
eventually, and the pair bound follows from the ground-set size.
Thus with $\sigma=\sum_{\rm small} x_i$,
\[
       \sum_{\rm small} x_i^2+
           \left\|\sum_{\rm small} v_i\right\|_2^2
                              \le h(\sigma)+O_k(A_0/a),
\]
since centering the ordinary degrees can only reduce their norm.
Each $v_i$ has $\ell_1$ norm at most $2l\min(x_i,1-x_i)$ by using
the row or its complement. The sum of the large-row vectors has
maximum norm $O_k(z/a)$ because there are at most $2z$ such rows.
The squared norm of this sum and its cross term with the small rows
are therefore $O_k(z A_0/a)$. By superadditivity we obtain
\begin{equation}\label{fine}
                       S\le B+h(z)+O_k(z A_0/a).
\end{equation}

\paragraph{The ordinary lower bound.}
On $a$ points take first all $k$-sets meeting a distinguished
set of $b$ points, choosing $b$ maximal without exceeding $t$.
Then complete to $t$ using edges through one further point
avoiding those $b$. Denote by $t_b$ the first count.
When $z\to\infty$ and $z=o(a)$ we have $b\sim z$. Indeed
$t_b/\binom ak\ge b/a$ implies $b=o(a)$, and
$t_b/D\sim b$ by counting the negligible overlaps, with
$0\le t-t_b<D$.

The first $b$ points have normalized degree one. For the further
point the degree in these units is $w=(t-t_b)/D+\lambda$ where
$\lambda=1-\binom{a-b-1}{l}/D$ is its degree in the first family.
Thus $0\le w\le1$ and
\[
     b+w=z+\epsilon,\qquad
     \epsilon=b-t_b/D+\lambda\asymp_k z^2/a .
\]
Indeed $b-t_b/D=\binom b2 l/(a-1)+O_k(b^3/a^2)$
by inclusion--exclusion through triples of distinguished points,
and $\lambda=O_k(b/a)$. The remaining degree sum is $lz-\epsilon$.
By Cauchy--Schwarz the ordinary objective in these units satisfies
\[
 S_{\rm ord}\ge b+w^2+\frac{(lz-\epsilon)^2}{a-b-1}
                   \ge h(z+\epsilon)+B-O_k(z\epsilon/a).
\]
The increment $h(z+\epsilon)-h(z)$ is at least $h(\epsilon)$.
For $0<\epsilon\le1$ it is also at least $2\epsilon\,\ph(z)$.
Indeed, integrate $h'=2\{\cdot\}$ up to the next integer or to the
endpoint of the increment, whichever comes first.
Using $h(\epsilon)\ge\frac12\min(\epsilon,\epsilon^2)$, we get
\[
   S_{\rm ord}\ge B+h(z)+c_k\big(\min(\epsilon,\epsilon^2)
                                              +\epsilon\,\ph(z)\big)
\]
for some $c_k>0$ eventually. For $\epsilon>1$ use $\ph(z)\le1/4$.
In absorbing the error we used $z/a=o(1)$ and
$z/(a\epsilon)=O_k(1/z)=o(1)$.

If $S>S_{\rm ord}$, then \eqref{mixbound} forces
$A_0=O_k(\ph(z))$, so \eqref{fine} applies.
But its error is $O_k(z\ph(z)/a)$ and is dominated by
the last gain since $\epsilon\asymp_k z^2/a$. If $\ph(z)=0$
there is already a strict gain with zero error.
This contradiction completes the comparison.
\end{proof}

\section{Transferring the mixed objective}

We now prove $\transfer_k$. If $t\le D_1$ we have $\strong_k$
and if $t/D_1\to\infty$ we have Lemma~\ref{linklemma}.
Thus along a putative sequence of failures we may suppose
$t>D_1$ and $t/D_1\to c=\ell+\delta\in[1,\infty)$ with
$\ell=\floor c$, $0\le\delta<1$. Enlarge the special class
to size $\floor{\beta n}$ where
$\limsup j/n<\beta<1/(k-1)$ and $\beta(k-1)\ne\delta$.
Here we use the notation of \eqref{star}--\eqref{del} with
$s=1$, $h=k-1$, $D=D_1$, $e=D_2$ and $g=D_3$.
Centering subtracts zero.

\paragraph{The full special rows.}
Apply the leading pattern argument of Section~\ref{patterns}.
The limiting set is empty or a singleton. Each special point has
capacity $D$, and each ordinary point has capacity
$(\beta(k-1)+o(1))D<D$. The upper bound $\ell+\delta^2$ in units
of $D^2$ is attained in the limit by $\ell$ full special rows
and one partial row if needed, disregarding an $o(D)$ discrepancy
in size. Thus $\ell$ special vertices have asymptotically full
degree and there is at most one other point of positive limiting
degree, of limiting mass $\delta$.
When $\delta>0$, that point has unused capacity and the score rule
forces every full row to be present and every remaining edge to
contain the partial point. A full row means all extensions through a
given special point. The score argument uses edges through the
partial point avoiding all full labels, of which there are
$(\delta+o(1))D$ present and $\Omega(D)$ absent.
At an integer limit the family contains, or is contained in, the
union of the $\ell$ full rows by the score rule.

The full-row base has
\[
       U=\ell D,\qquad S=\ell D^2+(n-1)\ell^2 e^2 .
\]
Indeed the ordinary vertices all have degree $\ell e$.
Write $\Delta=U-U_f$, $A=\binom\ell2$. For $\ell\ge2$,
$\Delta=A e+O(e/n)$. Comparing with the ordinary union
of stars, as in \eqref{junction}, gives
\[
  \frac{S_f+2(h+1) f\Delta+\Delta^2-S}{e^2}
        =-(\ell-1)\ell^2-2\ell A(h-1)+2(h+1)\ell A+A^2+o(1)
        =2\ell A+A^2+o(1).
\]
For $\ell=1$ the bases agree up to isolated points and $\Delta=0$.

\paragraph{Additions and deletions.}
Each addition to the mixed base has score $h\ell e$.
For $y=o(D)$ additions their objective is at most
$y^2+P_h(n-1,y)$ by $\strong_k$ just proved.
The same holds for $y/D\to\delta>0$ since the partial point
is common and its link is either ordinary or mixed, allowing
$\transfer_h$ at order $n-1$. Comparing with \eqref{add}
at $w=y+\Delta$, beyond the displayed gain we gain at least
\[
             2y((h+1)f-h\ell e+\Delta)-o(e y)
\]
for $y>0$. Increasing the link size from $y$ to $y+\Delta$
cannot decrease the optimum. To reduce the order by a bounded amount,
use the $O(y^2/n)$ bound of \eqref{shrink} for $y=o(D)$.
For $y/D\to\delta>0$ use $O(P_h(n-1,y)/n)=O(ey/n)$,
since $P_h(n-1,y)\le hye$.
The leading coefficient inside the parentheses is $(\ell+A)e$,
strictly positive even at $\ell=1$.

Deletions $z=o(D)$ apply only for $\ell\ge2$ since $t>D_1$.
Every deleted edge has base score at least $D$.
Use $\strong_k$ on the deletions themselves. For $z\le\Delta$,
take $\Delta-z$ additions in the ordinary construction and argue
as after \eqref{junction}. It loses only $O(ez)$ from the
comparison ignoring the link, while the mixed value drops by
at least $2Dz-O(z^2)$. For $z>\Delta$ use \eqref{del} at
$w=z-\Delta$. As before the gain is at least
$2D\Delta-O(e^2+ez+z^2/n)>0$.
This finishes $\transfer_k$ and the simultaneous induction.
The main theorem follows.\hfill$\square$

\clearpage
\appendix
\section{The scalar input and the finite reduction}\label{finiteapp}
For each $k\ge3$ put $q=1-2^{-1/k}$. We use the following
low-rank statement and its alternative for the higher ranks.
The law used in the reduction is always finite.

\begin{lemma}[Scalar certificate]\label{scalar}
For $k\in\{3,4,5\}$ set $q=1-2^{-1/k}$. Let $Y$ be a random variable
of finite support satisfying
\begin{equation}\label{conditions}
         2q-1\le Y\le1,\qquad
         \E Y=\E Y^2=q,\qquad \E(Y-q)^3\ge0 .
\end{equation}
For the sum $S$ of $k$ independent copies of $Y$ there is a
$c\in[1/4,3/4]$ with
\begin{equation}\label{bound}
         \E|S-c|+10^{-4}\E[Y^2(1-Y)^2]\le kq .
\end{equation}
\end{lemma}

The case $Y$ Bernoulli of parameter $q$ gives equality for every
$c\in[0,1]$, since $\Prob(S=0)=1/2$.
The proof below uses only finitely many moments and therefore
also gives \eqref{bound} without the finite-support hypothesis.
Only the finite statement is needed or asserted in the formal proof.

\begin{proposition}[Finite stability]\label{stab}
Fix $k\ge3$. For every finitely supported $Y$ satisfying
\eqref{conditions}, let $S$ be the sum of $k$ independent copies
of $Y$. Suppose that for each such law either \eqref{bound} holds
for some $c\in[1/4,3/4]$ or $\E|S-c|\le kq-10^{-5}$ for some
$c\in[0,1]$.
Then every maximizing family, up to complementation, differs
in at most $O_k(\binom nk/n)$ edges from a clique of size at least
$(1/2-O_k(1/n))\binom nk$. Both estimates are uniform in the
number of edges.
\end{proposition}

\section{A finite proof of stability}\label{finite}

\begin{proof}[Proof of Proposition~\ref{stab}]
Take $n$ large enough that $n\ge k$ and $32(k+1)^3/n<10^{-5}$.
The implicit constants can absorb the finitely many smaller orders.
Orient the maximizing family by complementation if necessary so that
$p=m/\binom nk\ge1/2$. Complementation preserves optimality at
the complementary size. Put
\[
          t=1-q,\quad \theta=q/t,\quad b=(2p)^{-1/k},\quad
          g_i=\frac{n d_i}{bkm}-1.
\]
Define a random variable $g$ by choosing a uniform vertex with
probability $b$ and returning $g_i$, and returning $-1$ otherwise.
Since $d_i\le D_1$ and $nD_1=k\binom nk$, we have
$-1\le g_i\le2b^{k-1}-1\le1$. Summing degrees gives
\[
    \E g=0,\qquad v=\E g^2=\frac{n\obj(\FF)}{b(km)^2}-1,
        \qquad \sum_i d_i g_i=kmv .
\]
If $j$ is the least integer with $\binom jk\ge m$, one can
put all $m$ edges on $j$ vertices. By Cauchy--Schwarz and optimality,
$\obj(\FF)\ge(km)^2/j$. Also
$(j-k)^k\le k!\binom{j-1}k\le k!m\le p n^k$, so
$bj\le nt+k$ since $b p^{1/k}=t$.
Consequently $v+1\ge n/(nt+k)$ and
\begin{equation}\label{variance}
                 \theta-4k/n\le v\le1 .
\end{equation}

\paragraph{Adjusting the variance.}
With probability $r$ use $Z=u g$, and otherwise a fresh fair sign.
Choose
\[
  (r,u)=
  \begin{cases}
    ((1-\theta)/(1-v),1)& v\le\theta,\\
    (1,\sqrt{\theta/v})& v>\theta.
  \end{cases}
\]
Then $Z$ is centered of variance $\theta$,
$1-r\le8k/n$, $\theta\le u^2\le1$ and $uv\ge\theta-4k/n$.
These follow from \eqref{variance} and $\theta\le1/2$.
Choose $\sigma\in\{1,-1\}$ with $\E(\sigma Z)^3\ge0$.
Then $Y=q+t\sigma Z$ meets \eqref{conditions}.
Define $y_i=q+t\sigma u g_i$. Each vertex is a separate atom
of the sampling procedure of weight $rb/n$, even if its value is
shared with another atom. The unmarked value $q-t\sigma u$ has
weight at least $r(1-b)$.

\paragraph{Restricting to the edges of the host.}
For every $k$-set $E$ let
\[
 S_E=\sum_{i\in E}y_i,\qquad
 \ell_E(c)=|S_E-c|-\sigma(2\one_{E\in\FF}-1)(S_E-c).
\]
All these losses are nonnegative. Put
\[
        \mu=k!(rb/n)^k,\qquad T=2m\mu=r^k k!\binom nk/n^k .
\]
The equality uses $2mb^k=\binom nk$. The independence of the $k$
draws implies that the unordered event of drawing the $k$ vertex
atoms of any given $E$ has probability $\mu$.
Since $|S-c|+\sigma(S-c)$ is nonnegative, dropping all other
outcomes gives
\[
  \mu\sum_{E\in\binom{[n]}k}\ell_E(c)+
       2\sigma\mu\sum_{E\in\FF}(S_E-c)
       \le \E|S-c|+\sigma(kq-c).
\]
The sum over $\FF$ is $m(kq-c+t\sigma u k v)$.
Moreover $0\le1-T\le9k^2/n$, by the union bound for a collision
and $1-r^k\le k(1-r)$. Using $t\theta=q$ gives, for $0\le c\le1$,
\begin{align}
 \mu\sum_E\ell_E(c)+kq
   &\le \E|S-c|+(1-T)(kq+\sigma(kq-c))+Ttk(\theta-uv)\nonumber\\
   &\le \E|S-c|+\epsilon,\qquad
                    \epsilon=32(k+1)^3/n.                       \label{lower}
\end{align}
This is the step that permits sampling with replacement in the
scalar inequality.

For $\epsilon<10^{-5}$ the alternative with a uniform gap is
impossible. Hence there is $c\in[1/4,3/4]$ with
\[
       \mu\sum_E\ell_E(c)\le\epsilon,\qquad
       \E[Y^2(1-Y)^2]\le10^4\epsilon.
\]
For large $n$, $\mu\binom nk\ge1/4$ and $rb\ge1/4$.
Thus the mean loss over all host edges is at most $4\epsilon$
and the mean of $y_i^2(1-y_i)^2$ over vertices is at most
$40000\epsilon$.

\paragraph{Rounding.}
Set $A=\{i:y_i<1/2\}$, and let $\GG=\FF$ for $\sigma=-1$,
$\GG=\binom{[n]}k\setminus\FF$ for $\sigma=1$. For every host edge,
\begin{equation}\label{edit}
 \one_{E\in\GG\triangle\binom Ak}
       \le 4\ell_E(c)+256k\sum_{i\in E}y_i^2(1-y_i)^2 .
\end{equation}
Indeed round $y_i$ to $\one_{i\notin A}$. The squared change
of the sum is at most $4k\sum_{i\in E}y_i^2(1-y_i)^2$ by
Cauchy--Schwarz. Unless the last term in \eqref{edit} is at
least one, the sum changes by less than $1/8$. Thus $S_E-c$
has modulus at least $1/8$ and is negative exactly on the clique.
A mismatch gives $\ell_E(c)\ge1/4$ by the choice of $\GG$.
Averaging \eqref{edit} bounds the edited fraction by
$(16+10240000k^2)\epsilon$.

If $\sigma=-1$ the target $\GG$ already has density at least one
half. For $\sigma=1$, the unmarked value satisfies
$q-tu\le-q/3$, since $u\ge\sqrt\theta\ge4\theta/3$.
Its contribution to the defect gives
$r(1-b)q^2/9\le10^4\epsilon$. Hence $1-b=O_k(\epsilon)$ and
$p-1/2=p(1-b^k)=O_k(\epsilon)$, so again $\GG$ has density at
least $1/2-O_k(\epsilon)$. The edit estimate proves the same
lower bound for the clique.
\end{proof}

\section{The polynomial majorants}\label{majorants}

Fix $k\in\{3,4,5\}$ and assume \eqref{conditions}. Write
\[
       a=\frac{q-\E Y^3}{q(1-q)},\qquad
       H(y)=y^2-(1-a)y-aq,\qquad D=\E H(Y)^2 .
\]
Here $a,D$ are scalar parameters, independent of the notation for
clique size. Since $Y^3\le Y^2$ and $\E(Y-q)^3\ge0$, we have
$0\le a\le1-2q$. Also $\E H(Y)=\E[YH(Y)]=0$, whence
\begin{equation}\label{defect}
          \E[Y^2(1-Y)^2]=D+a^2 q(1-q)\le D+a^2.
\end{equation}

The following rational parameters will be used. Put
$b=1-\omega a$ and $c=1/2+\xi a$.
The last column bounds $1-2q$ and hence also $a$.
\begin{center}\small
\begin{tabular}{@{}rrrrrrr@{}}
\toprule
$k$&$\Gamma$&$\omega$&$\xi$&$K$&$M$&$u$\\
\midrule
3&$17280$&$3/16$&$7/32$&$4$&$a(13-11a)/50$&$59/100$\\
4&$18144000$&$29/256$&$17/64$&$4096$&$a(2251-1650a)/10000$&$341/500$\\
5&$2048385024000$&$0$&$15/64$&$400000000$&$a(19622-13237a)/100000$&$3/4$\\
\bottomrule
\end{tabular}
\end{center}
In particular $b>0$, $1/4\le c\le3/4$ and $\Gamma/10000\le K$.
We have $0\le D\le M$. To see the upper bound, put
$\beta=1/3,7/30,7/40$ respectively and take the expectation of
\[
            H(Y)^2+(1-Y)(1-2q+Y)(Y-\beta a)^2 .
\]
The added term is nonnegative, and the fourth powers cancel.
The result is $2a q(1-q)^2+a^2 R_k(q)$ with
\[
 R_3(q)=\frac{17q^2-18q+1}{9},\qquad
 R_4(q)=\frac{1418q^2-1467q+49}{900},\qquad
 R_5(q)=\frac{2258q^2-2307q+49}{1600}.
\]
The two coefficients are bounded above separately by those of
$M$, using the enclosures of $q$ given in Appendix~\ref{checks}.

\subsection{Interpolation at half-integers}

Let $L_k$ be the even polynomial of degree at most $4k-2$ with
\[
      L_k(j+1/2)=j+1/2,\qquad L_k'(j+1/2)=1
                                           \quad(0\le j<k).
\]
This is ordinary Hermite interpolation of $\sqrt v$ at
$v=(j+1/2)^2$, followed by $v=x^2$. For all $x$,
$L_k(x)\ge |x|$. Indeed the interpolation remainder at $v>0$
away from the nodes has the sign of the $2k$th derivative
of $\sqrt v$, which is negative. This follows by applying Rolle's
theorem with the double roots at the interpolation nodes.
Use continuity at zero. In the formal proof, a direct factorization
of $\Gamma(L_k(x)-x)$ for $x\ge0$ gives the product
$\prod_{j=0}^{k-1}(2x-2j-1)^2$ times a polynomial with
nonnegative rational coefficients. Only real arithmetic is used.

Set
\[
      P(s)=\Gamma b^{4k-2} L_k((s-c)/b),\qquad
      F=\Gamma b^{4k-3}.
\]
Then $0<F\le\Gamma$ and $P(s)\ge F|s-c|$. It suffices to prove
\begin{equation}\label{target}
                       \E P(S)\le kqF-K(a^2+D).
\end{equation}
Indeed \eqref{defect} and $K\ge F/10000$ imply \eqref{bound}.

\subsection{Eliminating the higher moments}

Only moments through order $4k-2$ enter the calculation.
Write $m_j=\E Y^j$,
and define the sequence $g$ by
\[
 g_0=1,\qquad g_1=q,\qquad
             g_j=(1-a)g_{j-1}+aq g_{j-2}\quad(j\ge2).
\]
Then $m_j=g_j$ through $j=3$. In formal power series, with
$W(t)=1-(1-a)t-aqt^2$, we have
\begin{equation}\label{eliminate}
     \sum_{j\ge0}(m_j-g_j)t^j
            =\frac{t^4}{W(t)^2}\,\E\frac{H(Y)^2}{1-tY}.
\end{equation}
Indeed multiplication by $W(t)^2$ gives zero through order
three, and the coefficient at $j\ge4$ is $\E[Y^{j-4}H(Y)^2]$.
Define $U_j(y)=[t^j]t^4/((1-ty)W(t)^2)$.
If $D>0$, write $\nu$ for the law of $Y$ weighted by $H(Y)^2/D$.
Thus $m_j=g_j+D\int U_j(y)\,d\nu(y)$. For $D=0$ take any
probability law on $[-u,1]$ in the formulas containing $D$.

For two sequences let
\[
 (v*w)_j=\sum_{i=0}^j\binom ji v_i w_{j-i}, \qquad
             [P,v]=\sum_j ([x^j]P(x))v_j .
\]
For $0\le l<k$ put
\[
 T_l(y_1,\ldots,y_l)=
    [P,\,g^{*(k-l)}*U(y_1)*\cdots *U(y_l)] .
\]
Here $T_0=[P,g^{*k}]$ and $\deg_{y_1,\ldots,y_l}T_l\le4k-2-4l$
in total. By independence, and since $U$ starts at degree four,
\begin{equation}\label{mom-sum}
        \E P(S)=T_0+\sum_{l=1}^{k-1}\binom kl D^l
                            \int T_l\,d\nu^{\otimes l}.
\end{equation}
In particular the last kernel has degree at most two.

Expanding $T_0$ gives
\[
 kqF-T_0=a^2 G_k(a,q)+R(a)\big(2(1-q)^k-1\big),
\]
where for $k=3,4,5$ respectively
\[
 R(a)=10800a-8640,\quad
       17080875a/2-9072000,\quad
       -480090240000a-1024192512000.
\]
This defines $G_k$ as an ordinary polynomial. One can compute it
simply by dropping the terms in $a^0,a^1$ from $kqF-T_0$ and dividing
by $a^2$. The second summand vanishes at the required $q$.
The formal proof expands \eqref{mom-sum} as an identity in the
moments, so no symbolic computation outside the proof is assumed.

\section{The finite sign tests}\label{checks}

We give all the tests needed to establish \eqref{target}. In this
section $A=T_1$ and $B=T_2$. Every argument $y,z,w$ ranges over
$[-u,1]$, and $0\le a\le u$. The first test in every rank is
$G_k\ge K$.

\paragraph{Three summands.}
The coefficient of $yz$ in $B(y,z)$ is $7812$.
Consequently $\int B(y,z)\,d\nu(y)d\nu(z)\le\int B(y,y)\,d\nu(y)$
by nonnegativity of variance, the other terms being constant
or univariate. The two tests are
\[
             A(y)\le-4,\qquad A(y)+M B(y,y)\le-4 .
\]
They give $A(y)+D B(y,y)\le-4$ by affinity in $D$.
Together with \eqref{mom-sum} this proves \eqref{target}.

\paragraph{Reducing a symmetric quadratic.}
For $k=4,5$, let $l=k-1$. Write $T_l$ as a constant plus
a linear combination of $\sum y_i,\sum y_i^2,\sum_{i<j}y_i y_j$.
Define $J$ on $l-1$ inputs by keeping the constant and multiplying
the first two sums on those inputs by $l/(l-1)$ and the last
by $l/(l-2)$. This preserves the integral under independent
sampling from any common law. This reduction saves one variable.

\paragraph{Four summands.}
Set $U=(A(y)+A(z))/2+K/4$ and $V=B(y,z)$.
The tests, in addition to $G_4\ge K$, are
\begin{align*}
 A(y)+K/4&\le0,\qquad U+3 M V/4\le0,\\
 4(M/a)\big(U+3 M V/2+M^2 J(y,z)\big)&\le a(G_4-K).
\end{align*}
$M/a$ throughout denotes the linear polynomial given by the table,
including at zero. For $0\le D\le M$ these imply
\[
       4 D\big(U+3D V/2+D^2 J(y,z)\big)\le a^2(G_4-K).
\]
For $M>0$ expand the parenthesis in the degree-two Bernstein basis
at $D/M$. Its first two coefficients are nonpositive by the tests.
The last contributes its value at $M$ times $(D/M)^2$.
Multiplication by $4D$ proves the claim. A nonpositive last
coefficient gives a nonpositive contribution, and for a positive
one we use $(D/M)^3\le1$. When $M=0$ we have $D=0$. Average over $y,z$
to obtain \eqref{target}.

\paragraph{Five summands.}
Put
\[
 U=\frac{A(y)+A(z)+A(w)}3+\frac K5,\qquad
 V=\frac{B(y,z)+B(z,w)+B(y,w)}3,\qquad C=T_3(y,z,w).
\]
The four tests in addition to $G_5\ge K$ are
\begin{align*}
    A(y)+K/5&\le0,\\
    (A(y)+A(z))/2+K/5+2M B(y,z)/3&\le0,\\
    U+4M V/3+2M^2 C/3&\le0,\\
    5(M/a)\big(U+2M V+2M^2 C+M^3 J(y,z,w)\big)&\le a(G_5-K).
\end{align*}
Averaging the second test over the three pairs gives $U+2MV/3\le0$.
Thus the cubic $U+2DV+2D^2 C+D^3 J$ has its first three Bernstein
coefficients nonpositive at $D/M$ when $M>0$. Its value at $D$
is at most $(D/M)^3$ times its value at $M$. Multiplying by $5D$
and treating the sign of the last coefficient as for four summands
gives \eqref{target} after averaging. If $M=0$ then $D=0$.
This proves Lemma~\ref{scalar} subject to the tests.

\subsection{Exact arithmetic and reproducibility}

The following closed intervals enclose $q$, as verified by raising
$1-q$ to the $k$th power at their endpoints.
\[
\begin{array}{crr}
 k & \text{left endpoint} & \text{right endpoint}\\
 3 & .20629947 & .20629948\\
 4 & .15910358474628545 & .15910358474628546\\
 5 & .1294494367038758608 & .1294494367038758609
\end{array}
\]
For each test subtract the smaller side from the larger proposed
side. Use the whole $a$ interval except as follows. At rank three
bisect $[0,u]$ for both tests involving $A$. At rank four bisect
it for the test involving $A$ alone and the last test.
Transform $a$ and each point variable in the selected rectangle
affinely to $[0,1]$, keeping $q$ as a separate parameter.
In each coefficient, bound a positive multiple of $q^j$ using
the left endpoint and a negative multiple using the right.
For a second, short arithmetic check, multiply the resulting
coefficients by $10^6$ in ranks three and four and by one
in rank five, and round down to integers. All these operations
give lower bounds, since every new monomial is nonnegative.

For one transformed variable of degree at most $m$, the identity
\[
       x^i=\sum_{j=i}^m\binom{m-i}{j-i}x^j(1-x)^{m-j}
\]
follows from the binomial theorem. Use it in every variable
and check nonnegativity of the coefficients. Take the actual
individual degrees in ranks three and four. In rank five take
the common degree bounds $(17,14,14,14)$ in $(a,y,z,w)$,
including when some arguments are unused. The rational calculation
in the supplement gives the following counts and the minimum
integer coefficient in each rank after the change of basis.
\begin{center}\small
\begin{tabular}{@{}rrrr@{}}
\toprule
Rank & Tests before subdivision & Coefficients checked & Minimum\\
\midrule
3&3&205&77768085\\
4&4&4974&34202289736\\
5&5&303750&1448765777\\
\bottomrule
\end{tabular}
\end{center}
The formal proofs in ranks three and four use the same sign tests
with their own rational enclosures. The short calculation is
independent of the proof objects.

\paragraph{Checking many coefficients at once.}
At rank five each tensor has $18\cdot15^3=60750$ entries.
The formal proof checks all entries of a tensor at once.
Separating positive and negative monomials gives arrays
$(p_i)$ and $(n_i)$ of nonnegative integers. Index both arrays
in the same order. Choose $s$ so that every entry is
strictly less than $2^s$. For example a term of absolute coefficient
$c$ with exponents $i_j$ contributes at most
$c\,2^{\sum_j(m_j-i_j)}$ to any position. Add these bounds
before selecting $s$. Set
\[
 B=2^{s+1},\quad H=2^s\frac{B^{60750}-1}{B-1},\quad
             Z=\sum_i p_i B^i+H-\sum_i n_i B^i .
\]
Digit $i$ of $Z$ is exactly $p_i+2^s-n_i$,
between $1$ and $B-1$. No carry or borrow can cross a digit.
It is at least $2^s$ precisely when $p_i\ge n_i$.
Testing whether the bitwise intersection of $Z$ with $H$ equals
$H$ therefore checks every position. The packed value of a
one-dimensional column is $B^i(1+B)^{m-i}$. Products use the
appropriate powers of $B$ for the other variables, so the
transformed arrays need never be stored separately.
In Lean the decoding argument and the tensor product identity
reduce the five sign tests to integer comparisons in the kernel.

\section{A comparison valid at every higher rank}\label{allranks}
Put $q=1-2^{-1/k}$ and $\lambda=kq$. Consider a real variable $Y$
satisfying
\begin{equation}\label{law}
      2q-1\le Y\le1,\qquad \E Y=\E Y^2=q,\qquad
      \E(Y-q)^3\ge0 .
\end{equation}
Let $S$ be the sum of $k$ independent copies of $Y$.
Write $r=\E Y^3/q$, $v=\E Y^4/q$ and
$\Delta=\E[Y^2(1-Y)^2]$.

\begin{theorem}\label{higher}
For every integer $k\ge6$ the following assertions hold.
\begin{enumerate}
\item If $r\ge19/20$, then
$\E|S-1/2|+\Delta/10000\le\lambda$.
\item If $r\le19/20$, there is an $a\in[0,1]$ such that
$\E|S-a|\le\lambda-1/100000$.
\end{enumerate}
\end{theorem}

Thus $\inf_a\E|S-a|\le\lambda$, with equality only for the
Bernoulli law on $\{0,1\}$. Indeed $\Delta=0$ forces that support,
and for this law zero has probability $1/2$ in the sum, so the
absolute-deviation cost equals $\lambda$ at every $a\in[0,1]$.

We prove the second assertion in Appendices~\ref{major}--\ref{replay}
and the first by quartic majorants in Appendix~\ref{local}.
The formal proof uses only finite laws. To pass to an arbitrary
law, fix $k$ and match the first $j\ge4$ moments by a finite law
on the same interval, using Carath\'eodory's theorem. This preserves
the hypotheses and $\Delta$. As $j\to\infty$, polynomial
approximation gives weak convergence of the product measures.
The centers have a convergent subsequence in $[0,1]$.

\section{A majorant with finitely many frequencies}\label{major}

The interpolation at half-integers is motivated by the
Beurling--Selberg problem~\cite{lit} and by~\cite[Corollary 21]{clv}. A finite period allows
us to avoid quadrature.
Fix an integer $m\ge2$. Write $t_j=2\pi j/m$, $s_j=\sin(t_j/2)$ and
\begin{align*}
 w_j&=\frac{s_j+(\pi-t_j/2)\cos(t_j/2)}{m\pi s_j^2}
               \quad(1\le j<m),\\
 C_m&=\frac12-\frac1{4m}-\sum_{j=1}^{m-1}w_j(1-\cos(t_j/2)),\\
 M_m(x)&=C_m+\frac{x^2}{m}+V(x),\qquad
 V(x)=\sum_{j=1}^{m-1}w_j(1-\cos(t_j x)).
\end{align*}

\begin{lemma}\label{majorlemma}
All $w_j$ are positive. We have $M_m(x)\ge |x|$ on the real line
with equality precisely at $|x|\in\{1/2,3/2,\ldots,m-1/2\}$.
\end{lemma}
\begin{proof}
The numerator is $\sin y-y\cos y$ for $y=\pi-t_j/2\in(0,\pi)$.
Its derivative in $y$ is $y\sin y>0$, and it vanishes at zero.
The paired weights satisfy
\[
 w_j-w_{m-j}=\frac{\cos(t_j/2)}{m s_j^2},\qquad
 t_jw_j+t_{m-j}w_{m-j}=\frac{2}{m s_j}.
\]
At $x_i=i+1/2$, pairing the frequencies gives
\[
 V'(x_i)=D_i=\sum_{j=1}^{m-1}\frac{\sin(t_jx_i)}{m s_j},
 \qquad
 V(x_{i+1})-V(x_i)=\frac{D_i+D_{i+1}}2 .
\]
Here $D_0=1-1/m$ and for $1\le i+1<m$,
$D_{i+1}-D_i=(2/m)\sum_{j=1}^{m-1}\cos((i+1)t_j)=-2/m$
by the geometric series. Hence $f(x)=M_m(x)-x$ and $f'$ both
vanish at the $m$ indicated positive contacts.

On $[0,m]$, $f''$ is a polynomial of degree at most $m-1$ in
$\cos(2\pi x/m)$. It is not identically zero, since $f'(0)=-1$
and $f'(1/2)=0$. Thus it has at most $2m-2$ distinct zeros there.
The $m$ contacts already force $2m-1$ zeros of $f'$ by Rolle's
theorem. An extra zero of $f$ would force another. Also $f''$
cannot vanish at any contact, because its allowed zeros are used
up between the zeros of $f'$. Hence these are strict local extrema
at height zero. We have $f(0)>0$, since otherwise the mean value
theorem and $f'(0)<0$ force a further zero of $f'$ before $x_0$.
So $f\ge0$ throughout this interval. The identity
$f(x+m)=f(x)+2x$ extends the claim to $x\ge0$. Use evenness for
negative $x$.
\end{proof}

From now on $m=10$. With $b>0$, $t=t_j/b$ in each summand and
$\phi(t)=\E\exp(\ii tY)$, the lemma gives
\begin{equation}\label{upper}
 \E|S-a|\le bC_m+\frac{\lambda(1-q)+(\lambda-a)^2}{mb}
     + b\sum_{j=1}^{m-1}w_j\big[1-\re\{\ee^{-\ii at}\phi(t)^k\}\big].
\end{equation}
We now bound the weighted sum of the real parts from below
uniformly over laws satisfying \eqref{law}.

\section{Two moments and a quadratic correction}\label{tilt}

Change the probability measure by $Y^2/q$, writing $\nu$ for the
new law. Its first two moments are $r,v$. Put
\[
 Z_t(y)=\ii t+\frac{\exp(\ii t y)-1-\ii t y}{y^2},
 \qquad Z_t(0)=\ii t-t^2/2.
\]
Then $\phi(t)=1+q\E_\nu Z_t$. The original law constrains the
moments more than just $r^2\le v\le1$. In fact for $r\le19/20$,
\begin{equation}\label{strip}
 \begin{gathered}
 3q-2q^2\le r\le19/20,\qquad L_q(r)\le v\le U_q(r),\\
 L_q(r)=r^2+\frac q{1-q}(1-r)^2,\qquad
 U_q(r)=1-2q+2qr-\frac{q(1-r)^2}{(1-q)(1-2q)}.
 \end{gathered}
\end{equation}
For the lower bound on $r$ expand the third centered moment.
For the bounds on $v$ take expectations, under the original law,
of the following nonnegative polynomials in the same order.
\begin{align*}
 &((1-q)Y^2+(q-r)Y-q(1-r))^2,\\
 &(1-Y)(1-2q+Y)((1-2q)(1-q)Y-q(1-r))^2 .
\end{align*}

\begin{lemma}[Projected remainder]\label{tj}
For a fixed frequency write $Z=Z_t$, $e=\exp(-\ii at)$.
Choose any complex numbers $c,B,D$ and put $p=1+qc$.
Suppose $U\ge|\phi(t)|^{k-2}$. Then
\begin{align}
 \re(e\phi(t)^k)&\ge\E_\nu F(Y),\nonumber\\
 F(y)&=\re\!\left\{e\left[p^k+\lambda p^{k-1}(Z(y)-c)\right]\right\}
               -A\,|Z(y)-c-B(y-r)-D(y^2-v)|^2,\label{bracket}\\
 A&=\frac{\lambda(\lambda-q)}6(2|p|^{k-2}+U).\nonumber
\end{align}
\end{lemma}
\begin{proof}
For complex $x,p$ the Taylor remainder in $x^k$ about $p$ is at most
\[
 \frac{k(k-1)}6 |x-p|^2(2|p|^{k-2}+|x|^{k-2})
\]
in modulus. Integrate the second derivative along the segment with
weight $1-s$ and bound the $(k-2)$nd power of the norm by its chord.
At $x=\phi(t)$, we have
$x-p=q\E_\nu[Z(Y)-c-B(Y-r)-D(Y^2-v)]$.
Apply Jensen's inequality to the squared norm. The zeroth and
first order terms are exact.
\end{proof}

The numbers $B,D$ need not have any relation to $c$.
They remove much of the variation in $Z$ before the squared
remainder is estimated. The resulting inequality will be checked
jointly across all frequencies, with \emph{one} input value $y$.

\subsection{Bounding the power in the remainder}

For $0\le x\le37$ use the polynomial $P$ and its derivative $Q$,
\[
 P(x)=\sum_{i=0}^7\frac{2(-1)^i x^i}{(2i+2)!},\qquad Q=P'.
\]
For every real $z$ we have
\begin{equation}\label{damping}
   2(1-\cos(tz))\ \ge\
       t^2\big(P(x)-xQ(x)\big)z^2+t^4 Q(x)z^4 .
\end{equation}
Indeed for $u\in\R$, $2(1-\cos u)\ge u^2P(u^2)$ by the
alternating cosine bounds. They follow by repeated integration
starting at $\cos u\le1$. On $[0,40]$ the polynomial $P$ is convex
and decreasing. The Bernstein coefficients of $P''(40s)$ on
$[0,1]$ in degree five are
\[
 \frac1{180},\quad\frac1{315},\quad\frac1{540},\quad
 \frac{197}{187110},\quad\frac{20281}{34054020},\quad
 \frac{2036}{8513505}.
\]
Both $P(40)$ and $Q(40)$ are negative. This proves
\eqref{damping} up to $(tz)^2=40$ by a tangent line, and the
right side is nonpositive beyond that point.

The ratio of the fourth and second moments of $Y-Y'$ for an
independent copy $Y'$ is
\[
                   \eta=\frac{v-4qr+3q}{1-q}.
\]
Suppose $x\ge t^2\eta$. Take expectations of \eqref{damping}
at $z=Y-Y'$, and use $\E(Y-Y')^2=2q(1-q)$, $Q(x)\le0$ and
$\E\cos(t(Y-Y'))=|\phi(t)|^2$. This gives
\begin{equation}\label{att}
  |\phi(t)|^{k-2}
       \le\exp\left(-\frac{\lambda-2q}{2}(1-q)t^2P(x)\right).
\end{equation}
We can always use the trivial upper bound one instead.

\subsection{The pointwise test}

For each $j$ choose the parameters $c_j,B_j,D_j,U_j$
of Lemma~\ref{tj}. With $F_j$ defined by~\eqref{bracket}, put
\begin{align}
  G(y)&=\lambda-bC_m-\frac{\lambda(1-q)+(\lambda-a)^2}{mb}
       + b\sum_{j=1}^{m-1} w_j[F_j(y)-1].                       \label{gap}
\end{align}
It suffices to find $d_1,d_2\in\R$ such that
\begin{equation}\label{test}
   G(y)-d_1(y-r)-d_2(y^2-v)\ge 1/100000
                      \qquad(2q-1\le y\le1).
\end{equation}
Indeed the two last terms integrate to zero under $\nu$. Combining
\eqref{upper} and Lemma~\ref{tj} proves the second assertion.
All unknowns from the initial law have now been replaced by the
parameters $q,r,v$ of~\eqref{strip} and the real variable $y$.
The use of one common lower test in~\eqref{test} matters.
Estimating each integrated linear term by its own minimum can lose
the gap.

\section{Enclosing whole parameter sets}\label{cover}

We explain the three coverings used in the certificate. The rank
parameter is $u=1/k$. Use each rank $6,\ldots,31$ on its own.
The last range is the entire interval $0\le u\le1/32$.
Write $[l,h]$ for a range, with $l=h$ for the individual ranks.
For $L=\log2$ put
\[
   q(u)=1-\exp(-Lu),\qquad
   \lambda(u)=\int_0^L\exp(-tu)\,dt,\qquad q(u)=u\lambda(u).
\]
Write $q_0=q(l)$ and $q_1=q(h)$. The function $q$ increases and
$\lambda$ decreases. We no longer need any other dependence on the
integer rank in describing the set of moments.

\paragraph{The tilted moments.}
Use the strip for $q_0$ in~\eqref{strip}, since $L_q$ increases
and $U_q$ decreases with $q$ on the relevant range. For a rational
$p_0\le3q_0-2q_0^2$ the initial rectangle is
$[p_0,19/20]\times[0,1]$, in variables $r$ and $\xi$, with
\[
 v(r,\xi)=(1-\xi)L_{q_0}(r)+\xi U_{q_0}(r).
\]
Bisect in either coordinate. For a terminal rectangle of width
$w$ in the first coordinate put
\[
               c(\xi)=\frac{1-\xi}{1-q_0}-
                  \frac{\xi q_0}{(1-q_0)(1-2q_0)} .
\]
At each of the lower two corners decrease $v$ by
$\max\{c(\xi),0\}w^2/4$. At each upper corner increase it by
$\max\{-c(\xi),0\}w^2/4$. This encloses the curved strip between
the two chords by the exact interpolation error for a quadratic.
Thus every relevant $(r,v)$ is in the convex hull of the four
modified points. An upper bound $\bar\eta$ for $\eta$ follows by
checking those four points at $q_0,q_1$, since after clearing
$1-q$ the comparison is separately affine in $q$ and in $(r,v)$.

For $t=t_j/b$, if $x=t^2\bar\eta\le37$, use~\eqref{att} with
$q_1,\lambda(h)$ in place of $q,\lambda$ and $\max(P(x),0)$ in
place of $P(x)$. This is a valid common upper bound, since the
choice zero gives one. If the test $x\le37$ fails, simply use one.
The certificate uses nonnegative $\bar\eta$ and rounds the bound up.

\paragraph{The input value.}
Use both parameterizations $y=Es$ with $s\in[0,1]$ and
$E\in\{1,2q_0-1\}$. For the nine frequencies we have $0<t\le13/2$.
A degree-36 approximation is
\begin{equation}\label{Zpoly}
   Z_t(y)=\ii t+
       \sum_{\ell=0}^{36}\frac{(\ii t)^{\ell+2}y^\ell}{(\ell+2)!}
       +\delta_t,\qquad
        |\delta_t|\le\frac{(13/2)^{39}}{39!}<2^{-42}.
\end{equation}
Use the integral remainder for $\exp(\ii ty)$ along a real interval.
The bound holds at zero as well.

View the left side of~\eqref{test} as a function of the coordinates
\[
    (r,v,\ y,y^2,\ (Z_{t_j/b}(y))_{1\le j<m}).
\]
It is concave in this vector. Each square of an affine norm occurs
with a nonpositive multiplier. For the last coordinates, apart from
the errors $\delta_t$, the polynomial vector in $s$ is a convex
combination of its 37 Bernstein coefficients. At index $i$ these
coefficients are
\begin{equation}\label{vertices}
 E\frac{i}{36},\quad
 E^2\frac{i(i-1)}{36\cdot35},\quad
 \ii t+\sum_{\ell=0}^i
    \frac{\binom i\ell}{\binom{36}\ell}
           \frac{(\ii t)^{\ell+2} E^\ell}{(\ell+2)!}
        \quad(t=t_j/b).
\end{equation}
Indeed $s^\ell$ has the indicated binomial ratios in degree 36,
by the binomial theorem. For each real $s$ the same error vector
$\delta$ can be added at all indices. We allow an interval of radius
$2^{-42}$ on each real and imaginary component. Hence it is enough
to check \eqref{test} at these 37 points paired with each corrected
moment corner. If a bound does not suffice, subdivide the Bernstein
list at its midpoint by repeated averaging of adjacent entries.
To justify this rule, let the index of a control point be the
number of successes in 36 independent Bernoulli trials of parameter
$s$. The expected control point is the polynomial at $s$. Retaining
each success independently with probability $1/2$ gives parameter
$s/2$. Alternatively, converting each failure independently into
a success with probability $1/2$ gives parameter $(1+s)/2$.
Conditioning on the initial number of successes gives the two
lists of binomial averages. The verifier checks both halves.

\paragraph{The reciprocal rank.}
For the last interval the parameters $a,b,c_j,B_j,D_j,U_j$ are
constant throughout each terminal moment rectangle. The two
coefficients $d_1,d_2$ vary affinely in $u$ between their two
supplied values. To bound the cost of this interpolation, fix
a lifted point from~\eqref{vertices} and a frequency. Write
$C=c_j$, $m_0=|C|$, $\rho=q_1m_0\le3/5$ and $m_1=m_0/(1-\rho)$.
For $a'=0,1,2$ define
\[
 A_{a'}=(1-a'u)\lambda(u),\qquad
 D_*(z)=\sum_{n\ge0}\frac{(-z)^n}{n+1},\qquad
 z_{a'}=A_{a'} C D_*(q(u)C),\qquad F_{a'}^*=\exp(z_{a'}).
\]
These functions extend through $u=0$, and
$F_{a'}^*(1/k)=(1+qC)^{k-a'}$ since $zD_*(z)=\log(1+z)$ on this
disk. When $a'=2$ we use $\exp(\re z_2)$ to represent the modulus.

To bound the interpolation error, take $s_0=7/10$ and
$a_0=1/4+a's_0$. The integral for $\lambda$ gives
\[
 |\lambda|\le s_0,\quad |\lambda'|\le1/4,\quad |\lambda''|\le3/25,
 \quad |q'|\le s_0,\quad |q''|\le1/2.
\]
On $|z|\le\rho$ the series for $D_*$ gives
$|D_*|\le(1-\rho)^{-1}$, $|D_*-1|\le\rho/(2(1-\rho))$,
$|D_*'|\le(1-\rho)^{-1}$ and $|D_*''|\le(1-\rho)^{-2}$.
It follows by the chain and product rules that
\begin{align*}
 |\exp z_{a'}|&\le E_{a'}=
    \sup_{u\in[l,h]}\exp\{A_{a'}(\re C+m_1\rho/2)\},\\
 |z_{a'}'|&\le R_{a'}=(a_0+s_0^2m_0)m_1,\\
 |z_{a'}''|&\le T_{a'}=
  \big(3/25+a'/2+2a_0 s_0 m_0+
                  s_0(m_0/2+s_0^2m_0m_1)\big)m_1 .
\end{align*}
For brevity put
$J_{i,0}=E_i$, $J_{i,1}=E_iR_i$, $J_{i,2}=E_i(T_i+R_i^2)$.
These bound the norms of the first three orders of derivatives
starting at order zero, also for the modulus at $i=2$.

For a fixed lifted point write
$Z'=Z_t-c_j$ and $W=|Z'-B_j(y-r)-D_j(y^2-v)|^2$, using the
lifted coordinates and errors. The second derivative of the
normalized frequency term $F_j$ in \eqref{gap} is bounded by
\begin{equation}\label{curvature}
 J_{0,2}+\left(\frac{J_{1,0}}8+\frac{J_{1,1}}2+
              s_0 J_{1,2}\right)|Z'|
    +\frac{2(2J_{2,0}+U_j)+4J_{2,1}+2J_{2,2}}6 W .
\end{equation}
Indeed $\lambda(\lambda-q)$ and its first two derivatives are
bounded by $1,1,2$, respectively. The first three terms of
\eqref{gap} together have second derivative bounded by one
using $0\le a\le1$ and $b>1/2$. The affine dual terms have zero
second derivative.
Thus one plus the sum of~\eqref{curvature} with weights $bw_j$
bounds the absolute second derivative by a number $K$.
On a subinterval of length $d$ it is sufficient that both endpoint
tests hold with the extra margin $Kd^2/8$ by linear interpolation
with remainder. Bisect if necessary. This check applies to every
integer reciprocal within the subinterval and includes the limit
at zero.

\section{The global arithmetic}\label{replay}

The supplied witnesses satisfy the tests of
Appendix~\ref{cover} for ranks $6$ through $31$ and the interval
$0\le u\le 1/32$ of reciprocal ranks, including $u=0$.

Each rank or interval has a binary subdivision of the moment
rectangle in Appendix~\ref{cover}. Every split bisects one of
the two coordinates, and the verifier checks both children.
Each terminal rectangle carries one choice of $a,b$ and of
$c_j,B_j,D_j$ for each of the nine frequencies. The two
coefficients $d_1,d_2$ are specified at the endpoints of the
reciprocal interval and interpolated affinely between them.

\paragraph{Interval arithmetic.}
The verifier represents interval endpoints by integers in units
of $2^{-42}$. It checks magnitude bounds and rounds outwards,
using integer division and bisection for square roots. It checks
$0\le a\le1$, $b>1/2$ and $0<t\le13/2$ at each frequency.
For the reciprocal interval it checks $q_1|c_j|\le3/5$.
The transcendental functions are enclosed as follows.
\begin{itemize}
\item Use $\pi=16\arctan(1/5)-4\arctan(1/239)$ with 15 terms
of each alternating series, and
$\log2=2\sum_{i\ge0}3^{-2i-1}/(2i+1)$ with 18 terms.
The omitted tails before the two arctangent multipliers, and the
tail for $\log2$, are each below one unit.
\item For a real or complex exponential halve the argument until the
sum of absolute component bounds is at most $1/4$. Use Taylor
through degree 14, adding one unit on each component for the
remainder, then repeatedly square. The tail is at most
$2(1/4)^{15}/15!$. Sines and cosines use the imaginary axis.
For $\lambda(u)$ integrate the exponential series through degree
13 with $Lu\le1/8$, again allowing a unit.
\item For individual ranks use integer powers and the complex
modulus. On the tail use 58 terms of $D_*$ on the disk of
radius $3/5$, adding a unit on each component since
$(3/5)^{58}/(59(1-3/5))<2^{-42}$. The interpolation
calculation uses only the elementary bounds of
Appendix~\ref{cover}, with the complex 1-norm permitted in place
of the modulus in the linear error term.
\end{itemize}
The recorded verification checks 1,165 terminal moment rectangles,
including 89 for the entire tail. The largest tree depth is 12.
It visits 5,926 Bernstein lists, making 835,181 scalar comparisons.
A separate calculation uses 176-bit dyadic enclosures, a power
series in $32/k$ through degree 92 and a second Bernstein
coordinate in place of the second-derivative bound. It verifies
the same partition. The supplement gives the truncation estimate.
The formal proof uses its own rational witnesses and interval
reductions. This proves the second part of Theorem~\ref{higher}.

\section{The neighborhood of equality}\label{local}

We prove the first assertion of Theorem~\ref{higher} for all
$k\ge5$. The three quartic majorants below are also used in the
formal proof. The final polynomial comparison here uses one
additional convexity argument and a separate set of Bernstein tests.

Put $B=\ind_{\{Y\ge1/2\}}$, $T=Y-B$, $p=\E B$, $D=1-p$,
$R=\E T^2$. Write $N,W$ for sums of $k$ copies of $B,T$,
respectively, so $S=N+W$. We prove
\begin{equation}\label{localbound}
        \E|S-1/2|+\frac{kR}{4000}\le kq
          \qquad\text{if } \E Y^3/q\ge19/20 .
\end{equation}
Since $\Delta\le4R$ this suffices. Relative to the expression
\[
      S-\tfrac12+\ind_{\{N=0\}}(1-2W),
\]
the excess of the absolute value is respectively
$(2W-1)_+$, $(-2W-1)_+$, or at most $(-2W-3)_+$ for
$N=0,1,\ge2$. These are bounded by
\[
        \frac{13W^2(39W+40)^2}{70000},\qquad
        \frac{5W^2(8-5W)^2}{768},\qquad \frac{W^4}{16}.
\]
Subtracting the corresponding affine terms gives
$(13W-10)^2(117W^2+420W+700)/70000$,
$(5W+4)^2(5W^2-24W+48)/768$ and
$(W+2)^2((W-2)^2+8)/16$, respectively.

\paragraph{Parameters.}
The following letters are local to this calculation.
\[
 \begin{gathered}
 h=1/k,\qquad s=kR/D,\qquad v=k(R+p-q)/D,\qquad u=(k-1)p/D,\\
 X=v-s,\qquad L=s-v/2,\qquad H=-v/2 .
 \end{gathered}
\]
These parameters exist since $p\le4q<1$ for $k\ge5$. Define
$e=1-h$, $g=1-2h$, $f=1-3h$, $j=1-4h$, and for $i=1,\ldots,4$ put
\[
 U_i=k\E[(1-B)T^i]/D,\qquad V_i=k\E[BT^i]/D .
\]
Using $2\E BT=q-p-R$ gives
\[
 U_1=L,\qquad V_1=H,\qquad U_2+V_2=s,\qquad
 \Omega=\frac{k(q-\E Y^3)}D=U_2-U_3-V_1-2V_2-V_3 .
\]
Here $v\ge0$. As $kq\le\log2<7/10$,
$T^2\le2Y^2(1-Y)$ and $-2BT\le8Y^2(1-Y)$ yield
$kR\le7/100$ and $k(R+p-q)\le7/25$. Thus $kp\le1$,
$D\ge4/5$ and $\Omega\le7/160$. The two parameter ranges are
\begin{align*}
 kR\le1/100:\quad
  &0\le s\le1/80,\qquad 0\le v\le1/4,\qquad 0\le u\le7/10+v,\\
 kR\ge1/100:\quad
  &1/100\le s\le7/100+7h/80,\qquad 0\le v\le7/20,\\
  &0\le u\le(1-3h/10)(7/10+v-s).
\end{align*}
In both boxes $0\le h\le1/5$. Indeed $1/D\le1+5h/4$ and
$v^2\le4kp V_2/D\le5V_2\le5s$ by Cauchy--Schwarz.
The stronger displayed bound on $u$ follows from
$(1-7h/10)kp/D\le 7/10+X$ and
$1-h\le(1-3h/10)(1-7h/10)$.

Set $F=(1+hX)^k$, so $D^k F=1/2$. Then
\[
 1+X+eX^2/2+egX^3/6\le F\le1+X+2X^2/3=:8C .
\]
The lower bound follows from Taylor's theorem with nonnegative
fourth derivative. For the upper bound use $F\le\exp X$ and the
exponential series for $0\le X\le1/2$. For $X<0$ use
$\exp X\le1+X+X^2/2$. In particular $D^k\ge1/4$.

\paragraph{Four moments.}
For a vector $A=(A_i)_{i=1}^4$ put
\begin{align*}
 M_2(A)&=A_2+eA_1^2,\\
 M_3(A)&=A_3+3e A_2 A_1+egA_1^3,\\
 M_4(A)&=A_4+e(4A_3A_1+3A_2^2)+6egA_2A_1^2+egfA_1^4 .
\end{align*}
A prime on $M$ replaces $(e,g,f)$ by $(g,f,j)$.
The moments $\E[\ind_{\{N=0\}} W^i]/D^k$ are $M_i(U)$, and
$\E[\ind_{\{N=1\}} W^i]/D^k$ are
\begin{align*}
 Q_2&=uM_2'(U)+V_2+2e V_1 U_1,\\
 Q_3&=uM_3'(U)+V_3+3e V_2 U_1+3e V_1 M_2'(U),\\
 Q_4&=uM_4'(U)+V_4+4e V_3 U_1+6e V_2 M_2'(U)+4e V_1 M_3'(U).
\end{align*}
These follow by expansion, distinguishing the one high position
in the second case. Unconditionally $\E W^4=M_4(D(U+V))$.

For $A=U+V$ we have $M_4(DA)\le M_4(A)$. To verify this,
factor out $1-D$ from $M_4(A)-M_4(DA)$. The remaining expression
is a sum of three nonnegative terms. With $y=2e(1+D)A_1$, these are
\begin{align*}
 &A_4+2yA_3+y^2 A_2,\\
 &e[6g(1+D+D^2)-4e(1+D)^2+1+D]A_2 A_1^2,\\
 &e(1+D)[3A_2^2-A_2A_1^2+gf(1+D^2)A_1^4] .
\end{align*}
The first is a positive multiple of $\E[T^2(T+y)^2]$.
The square bracket in the second is smallest at $h=1/5$ for
fixed $D$, giving $(1-D)(7-2D)/5$. The last uses $gf\ge6/25$.

\paragraph{The final polynomials.}
After allowing $W^4/16$ on all outcomes, the coefficients in
orders $2,3,4$ for the two extra quartics are
\[
 (a,b,c)=(52/175,507/875,7699/35000),\qquad
 (d,p_1,r_1)=(5/12,-25/48,77/768).
\]
Consequently the total excess divided by $D^k$ is at most
\[
   \Psi=a M_2(U)+b M_3(U)+c M_4(U)
               +d Q_2+p_1 Q_3+r_1 Q_4+C M_4(U+V).
\]
Use $\Psi'=\Psi$ on the first box. On the second, increase the
bound to $\Psi'=\Psi+(7v/10)(7/160-\Omega)$.
The required comparison is
\begin{equation}\label{last}
               \Psi'\le \frac{999}{1000}s+eX^2/2+egX^3/6 .
\end{equation}
Indeed the expected reference expression equals
$kq-1/2+D^k(1-2L)$. As $1-2L+s=1+X$,
this proves a saving of at least $D^k s/1000\ge kR/4000$.

It remains to verify \eqref{last} on the two parameter ranges.
At fixed $U_2,V_2$ the two pairs of third and fourth moments
occur linearly. For $U_3,U_4$ their contribution is the integral
of a convex quadratic against the $T^2$-weighted low measure,
since the coefficient of $U_4$ is $c+u r_1+C>0$. Likewise
the coefficient of $V_4$ is $r_1+C>0$. We can therefore use
\[
  U=(L,s-z,(s-z)x,(s-z)x^2),\qquad
  V=(H,z,zy,zy^2),\qquad
  x\in\{-1,1/2\},\quad y\in\{-1/2,0\}.
\]
The resulting expression is convex in $z$, since its quadratic
coefficient is $3e(c-2r_1)+3gu r_1>0$. In the first box the
endpoints are $z=v^2/5$ and $z=s$. Testing both on the full box
also covers the feasible subset $v^2/5\le s$. In the second box
we use $z=0$ and $z=s$. Since the comparison is affine in $u$,
its two endpoint values suffice.

Map each interval of $h,s,v$ affinely to a unit parameter, using
$s=1/100+(3/50+7h/80)s'$ in the second box. For the right side
minus the left in~\eqref{last}, convert to Bernstein coefficients
in degrees $(3,6,8)$ in the first box and $(9,6,8)$ in the second.
The monomial $x^j$ contributes $\binom ij/\binom dj$ at index $i$
in degree $d$. Taking the product of these factors along the three
axes gives 8,064 nonnegative coefficients. There are
$12\cdot4\cdot7\cdot9$ in the first box and
$8\cdot10\cdot7\cdot9$ in the second, omitting repeated choices
when $z=0$ or $z=s$. This proves~\eqref{last} and completes the
proof of Theorem~\ref{higher}.

\section{Formal proof and reproducibility}\label{verification}
Proposition~\ref{stab} applies for every $k\ge3$, giving
Lemma~\ref{profile}. Together with the combinatorial induction
this proves Theorem~\ref{main}.

\paragraph{Formal proof.}
The supplement contains a formal proof in Lean~4.24.0~\cite{lean}
with Mathlib~\cite{mathlib}. The statement \texttt{Overlap.MainClaim}
uses a maximum defined independently of the recurrence. The theorem \texttt{Overlap.exact\_all} proves
the equality with one order threshold per rank, valid simultaneously
for every edge count. A separate theorem proves that the recursive
value is attainable at every order.

The formal proof uses finite estimates in place of the limiting
argument for the core patterns. Lean checks the scalar inequalities for finite
laws, including the dyadic enclosures and the integer comparisons
on all 1,165 terminal regions. No output of an external numerical
program is assumed.

\paragraph{Consequences.}
The formalization also gives the total-intersection and
constant-weight distance identities with attainment. Iterating
the ordinary star bound gives the additional formula
\[
       P_{a+d}(n+d,m)=d m^2+P_a(n,m)
       \qquad\left(a\ge1,\ d\ge0,\ m\le\binom na\right)
\]
for all sufficiently large $n$ at fixed $a,d$. The counting
identities in Lean are stated before division by the number of
pairs. Corollary~\ref{frequency} is proved in the text only.

\paragraph{Supplementary material.}
The ancillary files include the formal proof, the witness data,
and independent arithmetic checks for Appendices~\ref{checks},
\ref{replay} and~\ref{local}. The accompanying guide lists
the programs, dependency versions and expected outputs. The numerical
checks and the formal proof use different intermediate coefficients
in some cases.

\paragraph{AI assistance.}
Generative AI tools assisted with proof exploration, verification code, and editing.
The author is responsible for the paper’s entire content.


\begin{thebibliography}{99}\small\raggedright
\bibitem{ak} R.~Ahlswede and G.~O.~H.~Katona,
\href{https://doi.org/10.1007/BF01902206}{Graphs with maximal number of adjacent pairs of edges},
Acta Math.\ Acad.\ Sci.\ Hungar.\ \textbf{32} (1978), 97--120.
\bibitem{bey} C.~Bey,
\href{https://doi.org/10.1016/S0012-365X(03)00130-4}{An upper bound on the sum of squares of degrees in a hypergraph},
Discrete Math.\ \textbf{269} (2003), 259--263.
\bibitem{decaen} D.~de Caen,
\href{https://doi.org/10.1016/S0012-365X(97)00213-6}{An upper bound on the sum of squares of degrees in a graph},
Discrete Math.\ \textbf{185} (1998), 245--248.
\bibitem{clv} E.~Carneiro, F.~Littmann and J.~D.~Vaaler,
\href{https://doi.org/10.1090/S0002-9947-2013-05716-9}{Gaussian subordination for the Beurling--Selberg extremal problem},
Trans.\ Amer.\ Math.\ Soc.\ \textbf{365} (2013), 3493--3534.
\bibitem{gk} G.~Ge and X.~Kong,
\href{https://doi.org/10.1007/s11425-025-2602-6}{Set systems with the maximum total intersection number: An inverse problem of Erd\H os--Ko--Rado type theorems},
Sci.\ China Math.\ (2026), published online 9 June.
Related preprint by X.~Kong and G.~Ge,
\href{https://arxiv.org/abs/2004.01529v1}{On an inverse problem of the Erd\H os--Ko--Rado type theorems},
arXiv:2004.01529v1 (2020).
\bibitem{glm} V.~Gruslys, S.~Letzter and N.~Morrison,
\href{https://doi.org/10.1007/s11856-021-2132-2}{Lagrangians of hypergraphs II: When colex is best},
Israel J.\ Math.\ \textbf{242} (2021), 637--662.
\href{https://arxiv.org/abs/1907.09797v2}{arXiv:1907.09797v2}.
\bibitem{hky} S.~Huang, G.~O.~H.~Katona and E.~Yue,
\href{https://doi.org/10.1016/j.jcta.2026.106179}{The maximum sum of the sizes of all intersections within $m$-size families},
J.\ Combin.\ Theory Ser.~A \textbf{221} (2026), 106179.
\href{https://arxiv.org/abs/2407.12171v3}{arXiv:2407.12171v3}.
\bibitem{lit} F.~Littmann,
\href{https://doi.org/10.1090/S0002-9947-06-04121-3}{Entire majorants via Euler--Maclaurin summation},
Trans.\ Amer.\ Math.\ Soc.\ \textbf{358} (2006), 2821--2836.
\bibitem{mathlib} The mathlib Community,
\href{https://doi.org/10.1145/3372885.3373824}{The Lean mathematical library},
Proc.\ 9th ACM SIGPLAN Int.\ Conf.\ Certified Programs and Proofs (2020), 367--381.
\bibitem{lean} L.~de Moura and S.~Ullrich,
\href{https://doi.org/10.1007/978-3-030-79876-5_37}{The Lean 4 theorem prover and programming language},
Automated Deduction -- CADE 28, Lecture Notes in Comput.\ Sci.\ \textbf{12699} (2021), 625--635.
\bibitem{xfj} S.-T.~Xia, F.-W.~Fu and Y.~Jiang,
\href{https://doi.org/10.1016/j.disc.2007.07.081}{On the minimum average distance of binary constant weight codes},
Discrete Math.\ \textbf{308} (2008), 3847--3859.
\bibitem{zz} S.~Zhang and C.~Zhou,
\href{https://doi.org/10.1007/s10255-014-0421-9}{Bipartite graphs with the maximum sum of squares of degrees},
Acta Math.\ Appl.\ Sin.\ Engl.\ Ser.\ \textbf{30} (2014), 801--806.
\href{https://arxiv.org/abs/1109.4208v2}{arXiv:1109.4208v2}.
\end{thebibliography}
\end{document}